\documentclass[11pt,a4paper]{article}
\usepackage[utf8]{inputenc}
\usepackage{amsmath,amssymb,amsthm,mathtools}
\mathtoolsset{showonlyrefs=true}
\usepackage{graphicx}
\usepackage{xcolor}
\usepackage{epstopdf}
\usepackage[colorlinks=true]{hyperref}
\usepackage{tikz}
\usetikzlibrary{shapes,arrows}
\usetikzlibrary{positioning}
\usepackage{verbatim}
\usepackage{makeidx}
\usepackage{subcaption}
\usepackage{a4wide}
\usepackage{cite}

\theoremstyle{plain}
\newtheorem{theorem}{Theorem}[section]
\newtheorem{corollary}[theorem]{Corollary}
\newtheorem{lemma}[theorem]{Lemma}
\newtheorem{proposition}[theorem]{Proposition}

\theoremstyle{definition}

\newtheorem{example}[theorem]{Example}
\newtheorem{assumption}[theorem]{Assumption}
\theoremstyle{remark}
\newtheorem{remark}[theorem]{Remark}

\newcommand{\R}{\mathbb{R}}

\newcommand{\m}{\mathcal{M}[\rho]} 
\newcommand{\Rmax}{\rho_{\max}}

\title{Uncertainty quantification for nonlocal traffic flow: Sensitivity analysis and polynomial chaos methods}
\author{Jan Friedrich\textsuperscript{1}\,, Simone G\"ottlich\textsuperscript{2}\,, Elisa Iacomini\textsuperscript{3}\,, Fabian Ziegler\textsuperscript{2}*}
\date{\today}

\begin{document}

\maketitle
\footnotetext[1]{Chair of Optimal Control, Department for Mathematics, School of Computation, Information and Technology, Technical University of Munich, Boltzmannstraße 3, 85748 Garching b. Munich, Germany, \href{mailto:jan.friedrich@cit.tum.de}{jan.friedrich@cit.tum.de}.}
\footnotetext[2]{Department of Mathematics, University of Mannheim, B6, 28-29, 68159 Mannheim, Germany, \href{mailto:goettlich@uni-mannheim.de}{goettlich@uni-mannheim.de}, \href{mailto:fabian.ziegler@uni-mannheim.de}{fabian.ziegler@uni-mannheim.de}.}
\footnotetext[3]{Department of Environmental and Prevention Sciences, University of Ferrara, Corso Ercole I d'Este 32, 44121 Ferrara, Italy, \href{mailto:elisa.iacomini@unife.it}{elisa.iacomini@unife.it}.}
\renewcommand{\thefootnote}{\fnsymbol{footnote}}
\footnotetext[1]{Corresponding author: \href{mailto:fabian.ziegler@uni-mannheim.de}{fabian.ziegler@uni-mannheim.de} +49 621 181 2432.}
\renewcommand{\thefootnote}{\arabic{footnote}}
\begin{abstract}
Traffic flow models depend on data and parameters that are inherently uncertain, so assessing the reliability of model forecasts requires understanding how this uncertainty propagates. In this work, we consider a nonlocal traffic flow model and focus on its approximation by generalized polynomial chaos methods. We show that the solution is differentiable with respect to the uncertain parameter.
For a uniformly distributed parameter, this yields a first-order convergence rate for the truncated Legendre gPC expansion. 
Moreover, we consider both the stochastic Galerkin method and stochastic collocation with quadrature-based computation of the coefficients, and show that the stochastic Galerkin system consists of a symmetric
hyperbolic principal part and a nonlocal term without derivatives of the modes. Numerical experiments show fast convergence of both methods when the dependence on the parameters is smooth.
\end{abstract}

\medskip
\noindent\textbf{Keywords.} Traffic flow; uncertainty quantification; generalized polynomial chaos; stochastic Galerkin method; stochastic collocation; sensitivity analysis; nonlocal conservation laws.

\smallskip
\noindent\textbf{2020 Mathematics Subject Classification.} 35L65; 35R60, 65M70, 65M08.
\section{Introduction}
Uncertainty is inherent to traffic flow, arising from measurement errors, heterogeneous driver behaviour, uncertain initial or boundary data, and variations in model parameters \cite{bertino2020uncertainty,herty2020reconstruction,puppo2016fundamental,wurth2022data}. 
Uncertainty quantification describes how these effects propagate through the dynamics and approximates statistics such as the mean and variance of the traffic density.
In addition to Monte Carlo methods, a common approach is based on generalized polynomial chaos (gPC) expansions, whose coefficients can be computed non-intrusively, as in stochastic collocation, or intrusively, as in stochastic Galerkin projection \cite{bertaglia2022bi,tosin2021uncertainty,pareschi2021,dimasurv24,S21,Gottlieb2001}. For scalar conservation laws, random entropy solutions and numerical methods have been studied in \cite{mishraSchwab2012random,mishraRisebroSchwabTokareva2016, despresPerthame2016}. For hyperbolic systems, intrusive formulations require particular care, since hyperbolicity and entropy admissibility are not automatically inherited by the projected system \cite{abgrall2017uncertainty,poette2009uncertainty,wu2017stochastic,schlachter2018hyperbolicity,gersterHertySikstel2019,gersterHerty2020,meghaichiXing2026}. Applications of uncertainty quantification to traffic and pedestrian models can be found, among others, in \cite{herty2022hierarchical,herty2020reconstruction,iacomini2023overview,gersterHertyIacomini2021,LIU2025105104}.

In this work, we consider uncertainty propagation for the nonlocal traffic flow equation
\begin{equation}\label{eq:NLtraffic}
    \partial_t \rho(t,x) + \partial_x \left[ \rho(t,x) v(W * \rho)(t,x) \right]=0,
\end{equation}
where
\begin{equation}
    (W * \rho)(t,x)=\int_x^{x+\eta}\rho(t,y)W(y-x)\,dy.
\end{equation}
Here, $\rho$ denotes the traffic density, $v$ is the velocity law, and the nonnegative kernel $W$ describes the downstream interaction over a finite horizon $\eta>0$. Models of this type were introduced as nonlocal extensions of the classical Lighthill-Whitham-Richards (LWR) model \cite{lighthill1955kinematic,richards1956shockwaves,blandin2016well}; for overviews and further variants, we refer to \cite{chiarello2020overview,keimer2023nonlocal}. In contrast to the local LWR equation, the nonlocal model admits unique weak solutions without an additional entropy selection criterion (under suitable assumptions), and spatial regularity can be propagated over finite time intervals \cite{keimer2018multi,keimer2018bounded,KeimerPflug2017,CG25}. These properties result mainly from the regularizing effect of the nonlocal structure and make the model particularly attractive for sensitivity analysis and uncertainty quantification.

The literature on deterministic nonlocal conservation laws is by now extensive, including well-posedness, regularity, numerical approximation, and the nonlocal-to-local limit, e.g. \cite{blandin2016well,KeimerPflug2017,keimer2023nonlocal,huang2024asymptotic}. In particular, convergence to the corresponding local traffic model has been established under several assumptions on the initial data and for anisotropic kernels \cite{keimer2019local,coclite2020general,bressan2020entropy,bressan2020traffic,keimer2023singulardisc,KEIMER2025129307,zbMATH08005762,nonloc_loc_exp,arXiv:2511.15631,nonloc_loc_infty,Nonloc-to-loc-convex}. Uncertainty quantification for nonlocal conservation laws remains much less developed; recent contributions include stochastic nonlocal traffic models with random velocities or noise \cite{bohme2025nonlocal,bohme2026stochastic}. 

The purpose of the present paper is to connect the deterministic regularity of the nonlocal model with parametric sensitivity and polynomial-chaos approximation.
The main contributions are as follows. First, for a scalar uncertain parameter entering the initial datum, we prove differentiability of the parameter-to-solution map with values in $C([0,T];L^2(\mathbb R))$. 
The result also yields measurability of the random solution and extends to an uncertain maximal velocity. 
Second, combined with classical results on Legendre approximation, this
regularity yields a first-order algebraic convergence rate, in the polynomial
degree, for the truncated gPC projection of the solution with respect to a
uniformly distributed parameter. 
Third, we consider gPC approximations and identify the structure of the intrusive stochastic Galerkin system, which has symmetric hyperbolic principal part and the remaining
nonlocal term involves no spatial derivatives of the modes. If a sufficiently regular solution exists, this yields an $L^2$ estimate for the Galerkin modes.

The paper is organized as follows. Section~\ref{sec:regularity} develops the deterministic regularity estimates and the differentiability theory with respect to the uncertain parameter. Section~\ref{sec:gpc} recalls the gPC framework and derives the structural properties of the stochastic Galerkin system. Section~\ref{sec:numerics} presents numerical experiments for uncertain initial data and uncertain maximal velocities. Section~\ref{sec:conclusion} presents a conclusion and open questions.

 \section{Regularity results}\label{sec:regularity}
 
Let $(\Omega,\mathcal F,\mathbb P)$ be a probability space and let $\xi:\Omega\to U\subset\mathbb R^d$ be an absolutely continuous random variable with probability density $p_\Xi$.
For the differentiability analysis we restrict ourselves to a scalar uncertain parameter, i.e., $d=1$ and $\xi\in U\subset\mathbb R$. 
An extension of the arguments to several parameters under the corresponding multivariate \(C^1\)-assumptions should be possible; however, it is out of scope for this work.

The convergence rate of uncertainty quantification methods based on gPC, such as stochastic collocation and stochastic Galerkin methods, depends on the regularity of the solution with respect to the random input, i.e. the map $ \xi\mapsto \rho(t,\cdot,\xi)$.
Therefore, we establish differentiability of the solution map for nonlocal conservation laws with respect to the uncertain parameter.
In particular, we consider the stochastic-parametric nonlocal model
\begin{equation}
\begin{cases}\label{eq:stoc_id}
    \partial_t \rho(t,x,\xi) + \partial_x \left[ \rho(t,x,\xi) v(W * \rho)(t,x,\xi) \right]=0\\
     \rho(0,x,\xi)=\rho_0(x,\xi),
\end{cases}
\end{equation}
where
\begin{equation}
     (W * \rho)(t,x,\xi)=\int_{x}^{x+\eta} \rho(t,y,\xi) W(y-x) \ dy 
\end{equation}
with fixed $\eta>0$ and the support of $W$ in $[0,\eta]$.

\subsection{The deterministic case} 
We first recall the deterministic well-posedness framework and fix $\xi\in U$. In our setting, the parameter $\xi$ enters through the initial datum, so varying $\xi$ amounts to solving the same nonlocal conservation law for a family of initial conditions. For each fixed $\xi$, existence, uniqueness, and a maximum principle are available under rather general assumptions; see, for example, \cite{keimer2023nonlocal,coclite2022existence}. We use the following slightly stronger assumptions, consistent with \cite{coclite2022existence}:
\begin{assumption}\label{as:main}
    For a fixed $\xi \in U$ and $\rho_{\max}>0$ we assume
    \begin{itemize}
    \item $v\in C^\infty([0,\rho_{\max}];\R_{\geq 0})$, $v'\leq 0$,
    \item $W \in BV(\R),\ W\geq 0,\ \text{supp}W\subset [0,\eta],\ \int_\R W(x)dx=1,\ W$ is non-increasing on $(0,\eta)$, and $W\in W^{1,1}((0,\eta))$,
    \item $\rho_0(\cdot, \xi)\in W^{2,\infty} \cap L^{1}(\R;[0,\rho_{\max}])$.
\end{itemize}
\end{assumption}
Under Assumption~\ref{as:main}, well-posedness follows from \cite{coclite2022existence} and admits the regularity needed in this work:
\begin{theorem}[Well-posedness and regularity of the parameterized conservation law]\label{thm:wellposed}
    For every $T>0$, fixed $\xi \in U$ and under Assumption~\ref{as:main}, the deterministic problem \eqref{eq:stoc_id} admits a unique weak solution satisfying
    \[
    \rho(\cdot,\cdot,\xi)
    \in
    C([0,T];L^1_{\mathrm{loc}}(\mathbb R))
    \cap
    L^\infty((0,T);L^\infty(\mathbb R)).
    \]
    Additionally, the solution satisfies
    \[ \rho(\cdot,\cdot, \xi)\in C([0,T];L^p(\R))\cap L^\infty((0,T);L^\infty(\R)),\quad \text{for every }p\in[1,\infty).\]
    Moreover, the following maximum principle holds:
    \[
    0\leq \rho(t,x,\xi)\leq \|\rho_0(\cdot,\xi)\|_{L^\infty(\R)}\leq \rho_{\max}
    \quad \text{for a.e. }(t,x)\in(0,T)\times\R.
    \]
\end{theorem}
\begin{proof}
    The existence and uniqueness in $C([0,T];L^1_{\mathrm{loc}}(\R))$, as well as the maximum principle, follow from \cite[Theorem~2.1 and Corollary~2.1]{coclite2022existence}.
    Similarly to \cite[Lemma 2.11, Theorem 2.20]{KeimerPflug2017}, we also obtain the desired regularity for $L^1$ initial data. 
    In particular, by a change of variables the characteristic solution formula \cite[eq. (2.2)]{coclite2022existence} yields 
    $$\|\rho(t,\cdot,\xi)\|_{L^1(\R)}=\|\rho_0(\cdot,\xi)\|_{L^1(\R)}
    \text{ for every }t\in[0,T].$$
    Together with the $L^1_{\mathrm{loc}}$-continuity and
    nonnegativity of the solution, we obtain $\rho(\cdot,\cdot,\xi)\in C([0,T];L^p(\R))$ with $p=1$.
    For $p>1$ we use the same arguments as in \cite[Corollary 5.3, Item 1]{KeimerPflug2017}.
\end{proof}

A key observation for higher regularity of the solution and hence its differentiability with respect to $\xi$ is that the spatial derivative of the nonlocal term is bounded on $L^p$ without requiring a spatial derivative of its argument.

\begin{lemma}[Bounds for the nonlocal operator]\label{lem:nonlocal_operator}
Let $p\in[1,\infty]$ and $f\in L^p(\R)$
\begin{equation}\label{eq:Mdef}
    \mathcal M[f](x):=\int_0^\eta f(x+s)W(s)\,ds,
\end{equation}
where $W\in W^{1,1}(0,\eta)$. 
Then, for every $p\in[1,\infty]$,
\begin{equation}\label{eq:M-Lp}
    \|\mathcal M[f]\|_{L^p}\leq \|W\|_{L^1(0,\eta)}\|f\|_{L^p},
\end{equation}
and,
\begin{equation}\label{eq:Mx-Lp}
    \|\partial_x\mathcal M[f]\|_{L^p}\leq C_W\|f\|_{L^p},
\end{equation}
where
\begin{equation}\label{eq:CW}
    C_W:=|W(0)|+|W(\eta)|+\|W'\|_{L^1(0,\eta)}.
\end{equation}
If, in addition, $\partial_x^j f\in L^p$, then
\begin{equation}\label{eq:higher-M}
    \|\partial_x^{j+1}\mathcal M[f]\|_{L^p}
    \leq C_W\|\partial_x^j f\|_{L^p}.
\end{equation}
\end{lemma}
\begin{proof}
Estimate \eqref{eq:M-Lp} follows from Minkowski's integral inequality.
By writing \eqref{eq:Mdef} in the equivalent form
\[
    \mathcal M[f](x)=\int_x^{x+\eta}f(y)W(y-x)\,dy
\]
and applying Leibniz' rule we get, in the distributional sense,
\begin{equation}\label{eq:M-derivative}
    \partial_x\mathcal M[f](x)
    =W(\eta)f(x+\eta)-W(0)f(x)
    -\int_0^\eta f(x+s)W'(s)\,ds.
\end{equation}
Estimate \eqref{eq:Mx-Lp} follows immediately. Finally, spatial differentiation commutes with $\mathcal M$ whenever the weak derivative of $f$ exists, so that \eqref{eq:higher-M} follows by applying \eqref{eq:Mx-Lp} to $\partial_x^j f$.
\end{proof}

Next, we establish that the spatial regularity of the initial data postulated in Assumption \ref{as:main} remains for the solution of the nonlocal conservation law such that we obtain a higher regularity as stated in Theorem \ref{thm:wellposed}.

\begin{proposition}[Propagation of $W^{2,\infty}$-regularity]\label{prop:w2reg}
Let $T>0$ and suppose that Assumption~\ref{as:main} holds.
Then for fixed $\xi\in U$, the unique weak solution of the deterministic problem \eqref{eq:stoc_id}
satisfies
\begin{enumerate}
\item the following $W^{2,\infty}$-regularity:
\begin{equation}\label{eq:w2bound}
    \rho(\cdot,\cdot, \xi)\in L^\infty(0,T;W^{2,\infty}(\mathbb R)),
\end{equation}
\item and the following time continuity 
\begin{equation}\label{eq:H1-time-reg}
     \rho(\cdot,\cdot, \xi)\in C([0,T];H^1(\mathbb R))
    \cap C^1([0,T];L^2(\mathbb R)).
\end{equation}
\end{enumerate} 
\end{proposition}
\begin{proof}
    For readability, we postpone the proof to Appendix \ref{app:proof}.
\end{proof}

\subsection{Differentiability with respect to the random parameter}
With the established regularity results the aim of this subsection is to establish differentiability of the parameter-to-solution map
\[
    \xi\longmapsto \rho(\cdot,\cdot,\xi)
\]
with values in $C([0,T];L^2(\mathbb R))$. Therefore, we will show that for every $\xi\in U$ the derivative
\[
    z=\partial_\xi\rho(\cdot,\cdot,\xi)
\]
is the unique solution of
\begin{equation*}
\begin{cases}
    \partial_t z+\partial_x\left[
    v(\mathcal M[\rho])z
    +\rho v'(\mathcal M[\rho])\mathcal M[z]
    \right]=0,\\[1mm]
    z(0,x)=\partial_\xi\rho_0(x,\xi),
\end{cases}
\end{equation*}
where $\rho=\rho(\cdot,\cdot,\xi)$.
The latter equation is a local transport equation with a nonlocal source term.
Hence, we start by establishing the required regularity for such an equation.

\subsubsection{Regularity results for an auxiliary transport equation}
In this subsection, let
\[
    a\in L^\infty(0,T;W^{1,\infty}(\R))
\]
and consider
\begin{equation}\label{eq:local-transport}
       q_t+\partial_x(aq)=g
    \quad\text{in }(0,T)\times\R,
    \qquad
    q(0)=q_0. 
\end{equation}
Following \cite[Definition~2.3]{KeimerPflug2017}, for
$(t,x)\in[0,T]\times\R$ we denote by $X[t,x](\cdot)$ the
characteristic determined by
\[
    \frac{\mathrm d}{\mathrm d\tau}X[t,x](\tau)
    =
    a\bigl(\tau,X[t,x](\tau)\bigr),
    \qquad
    X[t,x](t)=x.
\]
Since $a$ is bounded and uniformly Lipschitz continuous in space,
these characteristics exist uniquely on $[0,T]$. Moreover, by
\cite[Lemmas~2.4 and~2.6]{KeimerPflug2017},
$x\mapsto X[t,x](\tau)$ is bi-Lipschitz and
\[
    \partial_xX[t,x](\tau)
    =
    \exp\left(
        \int_t^\tau
        a_x\bigl(r,X[t,x](r)\bigr)\,\mathrm dr
    \right)
\]
for almost every $x\in\R$.
Then we define, for $s,t\in[0,T]$ the solution operator as
\[
    [S_a(t,s)q](x)
    :=
    q\bigl(X[t,x](s)\bigr)\,
    \partial_xX[t,x](s).
\]
Although below we only use $S_a(t,s)$ for $s\leq t$, the formula
is well-defined in both time directions.

\begin{lemma}[Solution operator of the local transport equation]
\label{lem:local-transport}
Let $T>0$ and
$a\in L^\infty(0,T;W^{1,\infty}(\R))$. Then the following holds:
\begin{enumerate}
    \item For $0\leq s\leq t\leq T$, the operator $S_a(t,s)$ is
    bounded on $L^2(\R)$, satisfies
    \begin{equation}
        \|S_a(t,s)\|_{\mathcal L(L^2)}
        \leq
        \exp\left(
            \frac12\int_s^t
            \|a_x(\tau)\|_{L^\infty}\,\mathrm d\tau
        \right).
        \label{eq:local-transport-L2}
    \end{equation}
    Moreover, for every $q\in L^2(\mathbb R)$, the map $$(s,t)\mapsto S_a(t,s)q\in L^2(\mathbb R)$$ is continuous on $\{0\le s\le t\le T\}$.

    \item If $q_0\in L^2(\R)$ and
    $g\in L^1(0,T;L^2(\R))$, then
    \begin{equation}\label{eq:sol-operator-source}
                q(t)
        =
        S_a(t,0)q_0
        +
        \int_0^tS_a(t,\tau)g(\tau)\,\mathrm d\tau
    \end{equation}
    is the unique weak solution of \eqref{eq:local-transport} in
    $C([0,T];L^2(\R))$.

    \item If, in addition,
    $a\in L^\infty(0,T;W^{2,\infty}(\R))$, then $S_a(t,s)$ is
    bounded on $H^1(\R)$ and there exists $C_{1,T}>0$ such that
    \begin{equation}
        \|S_a(t,s)\|_{\mathcal L(H^1)}
        \leq C_{1,T},
        \qquad 0\leq s\leq t\leq T.
        \label{eq:local-transport-H1}
    \end{equation}
Moreover, for every $q\in H^1(\mathbb R)$, the map 
$$(s,t)\mapsto S_a(t,s)q\in H^1(\mathbb R)$$
is continuous on $\{0\le s\le t\le T\}$.
\end{enumerate}
\end{lemma}
\begin{proof}
    For readability, we postpone the proof to Appendix \ref{app:proof-loc-transport}.
\end{proof}

The previous lemma helps us to establish results for a transport equation with an additional nonlocal source term.
\begin{lemma}
\label{lem:linearized-estimate}
Let $T>0$,
\[
    a,b\in L^\infty(0,T;W^{1,\infty}(\R)),
    \qquad
    z_0\in L^2(\R),
    \qquad
    f\in L^1(0,T;L^2(\R)).
\]
Then the problem
\begin{equation}
\left\{
\begin{aligned}
    \partial_t z
    +\partial_x\bigl(a(t,x)z+b(t,x)\mathcal M[z]\bigr)
    &=f,
    \\
    z(0,x)&=z_0(x)
\end{aligned}
\right.
\label{eq:linearized-abstract}
\end{equation}
admits a unique weak solution
\[
    z\in C([0,T];L^2(\R)).
\]
Moreover,
\begin{equation}
    \|z(t)\|_{L^2}
    \leq
    \exp\left(\int_0^t C(s)\,\mathrm ds\right)
    \left(
        \|z_0\|_{L^2}
        +
        \int_0^t\|f(s)\|_{L^2}\,\mathrm ds
    \right),
\label{eq:linearized-L2-estimate}
\end{equation}
where
\[
\begin{aligned}
    C(s)
    &:=
    \frac12\|a_x(s)\|_{L^\infty}
    +\|b_x(s)\|_{L^\infty}\|W\|_{L^1(0,\eta)}
    +\|b(s)\|_{L^\infty}C_W.
\end{aligned}
\]
If, in addition,
\[
    a,b\in L^\infty(0,T;W^{2,\infty}(\R)),
    \qquad
    z_0\in H^1(\R),
    \qquad
    f=0,
\]
then there exists $C_{2,T}>0$ such that
\begin{equation}
    z\in C([0,T];H^1(\R)),
    \qquad
    \|z(t)\|_{H^1}
    \leq C_{2,T}\|z_0\|_{H^1}.
\label{eq:linearized-H1-estimate}
\end{equation}
\end{lemma}
\begin{proof}
    For readability, we postpone the proof to Appendix \ref{app:proof-lin-estimate}.
\end{proof}

\begin{remark}
   Note that the inequality \eqref{eq:linearized-L2-estimate} particularly yields for $f=0$
\begin{equation}
    \|z(t)\|_{L^2}
    \leq
    \exp\left(\int_0^t C(s)\,\mathrm ds\right)
    \|z_0\|_{L^2}.
\label{eq:linearized-L2-homogeneous}
\end{equation}
\end{remark}

\subsubsection{Main results}
Having established the desired regularity for the auxiliary problem we can now state our main results.

\begin{theorem}[Differentiability with respect to the random parameter]\label{thm:diff}
Let $U\subset\mathbb R$ be open, $T>0$ and let Assumption \ref{as:main} hold. Assume additionally that
\begin{equation}\label{eq:C1initial}
    \xi\longmapsto \rho_0(\cdot,\xi)
    \in C^1(U;H^1(\mathbb R)),
\end{equation}
and that for every compact interval $U_0\Subset U$,
\begin{equation}\label{eq:uniform-initial}
    \sup_{\zeta\in U_0}
    \left(
    \|\rho_0(\cdot,\zeta)\|_{L^1}
    +\|\rho_0(\cdot,\zeta)\|_{W^{2,\infty}}
    \right)<\infty.
\end{equation}
Then the parameter-to-solution map
\[
    \xi\longmapsto \rho(\cdot,\cdot,\xi)
\]
is differentiable from $U$ into $C([0,T];L^2(\mathbb R))$. For every $\xi\in U$, the derivative
\[
    z=\partial_\xi\rho(\cdot,\cdot,\xi)
\]
is the unique solution of
\begin{equation}\label{eq:sensitivity}
\begin{cases}
    \partial_t z+\partial_x\left[
    v(\mathcal M[\rho])z
    +\rho v'(\mathcal M[\rho])\mathcal M[z]
    \right]=0,\\[1mm]
    z(0,x)=\partial_\xi\rho_0(x,\xi),
\end{cases}
\end{equation}
where $\rho=\rho(\cdot,\cdot,\xi)$.
\end{theorem}
\begin{proof}
Fix $\xi\in U$ and choose a compact interval $U_0\Subset U$ containing $\xi$ in its interior. By Proposition~\ref{prop:w2reg} and \eqref{eq:uniform-initial}, there exists a $C_{T,U_0}>0$ such that
\begin{equation}\label{eq:uniform-rho-w2}
    \sup_{\zeta\in U_0}
    \|\rho(\cdot,\cdot,\zeta)\|_{L^\infty(0,T;W^{2,\infty})}
    \leq C_{T,U_0}.
\end{equation}
For sufficiently small $h\neq0,\ t\in (0,T],\ x\in \R$, we define 
\[
    \rho_h(t,x):=\rho(t,x,{\xi+h}),\qquad \rho(t,x):=\rho(t,x,\xi),
    \qquad
    z_h(t,x):=\frac{\rho_h(t,x)-\rho(t,x)}{h},
\]
and set
\[
    m_h:=\mathcal M[\rho_h],\qquad m:=\mathcal M[\rho].
\]
Subtracting the conservation laws for $\rho_h$ and $\rho$ and dividing by $h$ gives
\[
    \partial_tz_h+\partial_x\left[
    \frac{\rho_hv(m_h)-\rho v(m)}{h}
    \right]=0.
\]
Since $\mathcal M$ is linear, we have
\begin{equation}\label{eq:nhn}
    m_h-m=h\mathcal M[z_h],
\end{equation}
and with the mean value theorem, we obtain 
\[
    \frac{v(m_h)-v(m)}{h}=\alpha_h\mathcal M[z_h],\quad
\text{ with }    \alpha_h:=\int_0^1v'\bigl(m+\theta(m_h-m)\bigr)\,d\theta.
\]
Therefore $z_h$ satisfies the linear equation
\begin{equation}\label{eq:zh-exact}
    \partial_tz_h+\partial_x\bigl(a_hz_h+b_h\mathcal M[z_h]\bigr)=0,
\end{equation}
where
\begin{equation}\label{eq:ahbh}
    a_h:=v(m_h),\qquad b_h:=\rho\alpha_h.
\end{equation}
By \eqref{eq:uniform-rho-w2}, Lemma~\ref{lem:nonlocal_operator}, and $v\in C^\infty$,
\begin{equation}\label{eq:uniform-ahbh}
    \sup_{|h|<h_0}\left(
    \|a_h\|_{L^\infty(0,T;W^{2,\infty})}
    +\|b_h\|_{L^\infty(0,T;W^{2,\infty})}
    \right)<\infty.
\end{equation}
Moreover, \eqref{eq:C1initial} implies
\[
    \sup_{|h|<h_0}\|z_h(0)\|_{H^1}<\infty.
\]
Applying the $H^1$ estimate of Lemma~\ref{lem:linearized-estimate} to \eqref{eq:zh-exact} yields
\begin{equation}\label{eq:uniform-zh}
    \sup_{|h|<h_0}\|z_h\|_{L^\infty(0,T;H^1)}<\infty.
\end{equation}
In one space dimension, $H^1(\mathbb R)\hookrightarrow L^\infty(\mathbb R)$, so the difference quotients are also uniformly bounded in $L^\infty((0,T)\times\mathbb R)$.

Set
\[
    a:=v(m),\qquad b:=\rho v'(m),
\]
and let $z$ be the unique solution of \eqref{eq:sensitivity}; existence and uniqueness follow from Lemma~\ref{lem:linearized-estimate}. From \eqref{eq:nhn}, \eqref{eq:uniform-zh}, and Lemma~\ref{lem:nonlocal_operator}, the mean value theorem gives the existence of $C>0$ such that
\begin{equation}\label{eq:coeff-convergence}
    \|a_h-a\|_{L^\infty(0,T;W^{1,\infty})}
    +\|b_h-b\|_{L^\infty(0,T;W^{1,\infty})}
    \leq C|h|.
\end{equation}
Here the bound for the spatial derivative of $b_h-b$ uses the local boundedness of $v'''$, which follows from $v\in C^\infty$ on the bounded range of $m$ and $m_h$.

Let $e_h=z_h-z$. Subtracting the equations for $z_h$ and $z$ yields
\begin{equation}\label{eq:eh}
    \partial_te_h+\partial_x\bigl(ae_h+b\mathcal M[e_h]\bigr)
    =-\partial_x\left( (a_h-a)z_h+(b_h-b)\mathcal M[z_h]\right).
\end{equation}
Using \eqref{eq:uniform-zh}, \eqref{eq:coeff-convergence}, and Lemma~\ref{lem:nonlocal_operator},
\begin{equation}\label{eq:Fh}
    \|\partial_x \left( (a_h-a)z_h+(b_h-b)\mathcal M[z_h]\right)\|_{L^1(0,T;L^2)}\leq \tilde C|h|\longrightarrow0,
\end{equation}
for $\tilde C>0$. Furthermore,
\[
    e_h(0)=
    \frac{\rho_0(\cdot,\xi+h)-\rho_0(\cdot,\xi)}{h}
    -\partial_\xi\rho_0(\cdot,\xi),
\]
so that \eqref{eq:C1initial} implies
\begin{equation}\label{eq:eh0}
    \|e_h(0)\|_{L^2}\longrightarrow0.
\end{equation}
Applying the estimate \eqref{eq:linearized-L2-estimate} to \eqref{eq:eh} shows that 
\[
    \sup_{t\in[0,T]}\|e_h(t)\|_{L^2}
    \longrightarrow0.
\]
Thus
\[
    z_h\longrightarrow z
    \qquad\text{in }C([0,T];L^2(\mathbb R)),
\]
which proves the claim.
\end{proof}

Additionally, we obtain the following result on the measurability of the stochastic-space formulation.

\begin{corollary}[Measurability and stochastic-space regularity]\label{cor:main}
Let $\xi$ be a real-valued random variable with density $p_\Xi$ whose support $K$ is a compact subset of $U$. Assume the hypotheses of Theorem~\ref{thm:diff} on a neighborhood of $K$. Then
\[
    \xi\longmapsto\rho(\cdot,\cdot,\xi)
\]
is Borel measurable as a map from $K$ into $C([0,T];L^2(\mathbb R))$ and
\begin{equation}\label{eq:stoch-space}
    \rho\in L^2_{p_\Xi}\bigl(K;C([0,T];L^2(\mathbb R))\bigr).
\end{equation}
\end{corollary}
\begin{proof}
Theorem~\ref{thm:diff} implies continuity of the parameter-to-solution map $\xi\mapsto\rho(\cdot,\cdot,\xi)$ from $K$ into the separable Banach space $C([0,T];L^2(\mathbb{R}))$. Thus, it is Borel measurable and by Pettis' theorem strongly measurable.
Since $K$ is compact,
\[
    \sup_{\xi\in K}\|\rho(\cdot,\cdot,\xi)\|_{C([0,T];L^2)}<\infty.
\]
Consequently,
\[
    \int_K\|\rho(\cdot,\cdot,\xi)\|_{C([0,T];L^2)}^2p_\Xi(\xi)\,d\xi<\infty,
\]
which proves \eqref{eq:stoch-space}.
\end{proof}

We first comment on some aspects of Theorem~\ref{thm:diff}.

\begin{remark}[Role of the nonlocal term]\label{rem:nonlocal-regularization}
The crucial structural property is \eqref{eq:Mx-Lp}: the nonlocal term is one derivative smoother than its argument, e.g. both $\mathcal M[z]$ and $\partial_x\mathcal M[z]$ can be controlled by $\|z\|_{L^2}$.
On the one hand, this ensures that the solution inherits the regularity of the initial data.
On the other hand, this property gives the uniform $H^1$ bound \eqref{eq:uniform-zh} which is needed for the proof of Theorem \ref{thm:diff}.
For the local LWR equation neither argument is available in general, since shocks may develop even for smooth initial data.
\end{remark}

\begin{remark}[Higher-order stochastic regularity]\label{rem:higher-order}
Theorem~\ref{thm:diff} establishes first-order parametric regularity and therefore does not, by itself, imply spectral convergence of stochastic collocation or stochastic Galerkin approximations. Higher-order or spectral convergence requires correspondingly higher regularity, typically analyticity, of the parameter-to-solution map. The argument above provides a starting point for deriving higher-order sensitivity equations under stronger assumptions.
\end{remark}

Moreover, we can derive a similar differentiability result if we have the same  uncertainty not only in the initial data but also in a multiplicative fashion in the velocity.
In particular, the next corollary includes the case of a purely uncertain velocity by considering $\rho_0$ independent of $\xi$.  
\begin{corollary}[Joint uncertainty in velocity and initial datum]\label{cor:uncertain_joint}
Assume the hypotheses of Theorem~\ref{thm:diff}
and let 
\[
    V\in C^1(U;\mathbb R_{\geq0}).
\]
Consider
\begin{equation}\label{eq:random-vmax}
    \partial_t\rho+
    \partial_x\left[V(\xi)\rho v(\mathcal M[\rho])\right]=0,
    \qquad \rho(0,x,\xi)=\rho_0(x,\xi).
\end{equation}
Then $\xi\mapsto\rho(\cdot,\cdot,\xi)$ is differentiable into $C([0,T];L^2(\mathbb R))$.
\end{corollary}

\begin{proof}
Fix $\xi\in U$ and choose a compact interval $U_0\Subset U$ containing $\xi$ in its interior. Since $V$ is bounded on $U_0$, there exists $\widehat{V}>0$ such that $0\leq V(\zeta)\leq\widehat{V}$ for $\zeta\in U_0$.
We consider the deterministic equation
\[
\partial_\tau u+\partial_x\bigl(uv(\mathcal M[u])\bigr)=0
\]
with $\tau \in (0,T_*]$ and $T_*:=\widehat{V} T$.
Similar to \eqref{eq:sol-operator-source}, see also \cite[Theorem 2.20]{KeimerPflug2017}, the solution of the deterministic equation can be expressed in terms of the characteristics.
In particular, for fixed $\zeta\in U_0$ we define $u_\zeta$ as the solution with the corresponding initial data $\rho_0(\cdot,\zeta)$. Then, we get
\[
    u_\zeta(\tau,x)=\rho_0(X[\tau,x](0),\zeta)\partial_x X[\tau,x](0),
    \qquad 0\leq\tau\leq T_*.
\]
For more details on the characteristics we refer to \cite{KeimerPflug2017}.
Since $V(\zeta)$ is independent of $(t,x)$, the change of variables $\tau=V(\zeta)t$ shows that the solution of \eqref{eq:random-vmax} is represented by
\begin{equation}\label{eq:time-rescaling}
    \rho(t,\cdot,\zeta)=u_\zeta(V(\zeta)t,\cdot),
    \qquad t\in[0,T].
\end{equation}
Theorem~\ref{thm:diff}, applied on the time interval $[0,T_*]$, implies that for $h\to 0$
\[
    z_h:=\frac{u_{\xi+h}-u_\xi}{h}\longrightarrow z
    \qquad\text{in }C([0,T_*];L^2(\R)),
\]
where $z$ is the sensitivity with respect to the initial datum.
Moreover, Proposition~\ref{prop:w2reg} and \eqref{eq:H1-time-reg} give $u_\xi\in C^1([0,T_*];L^2(\R))$ with
\[
    \partial_\tau u_\xi
    =-\partial_x\bigl(u_\xi v(\mathcal M[u_\xi])\bigr).
\]
Using \eqref{eq:time-rescaling}, decompose the difference quotient as
\begin{align*}
    \frac{\rho(t,x,\xi+h)-\rho(t,x,\xi)}{h}
    ={}&\frac{u_{\xi+h}(V(\xi+h)t,x)-u_\xi(V(\xi+h)t,x)}{h}\\
    &+\frac{u_\xi(V(\xi+h)t,x)-u_\xi(V(\xi)t,x)}{h}.
\end{align*}
For the first term we estimate, for $t\in[0,T]$,
\begin{align*}
      \left\|\frac{u_{\xi+h}-u_\xi}{h}(V(\xi+h)t,\cdot)-z(V(\xi)t,\cdot)\right\|_{L^2}
    \leq&\sup_{\tau\in[0,T_*]}\left\|\frac{u_{\xi+h}-u_\xi}{h}(\tau,\cdot)-z(\tau,\cdot)\right\|_{L^2}\\&
    +\bigl\|z(V(\xi+h)t,\cdot)-z(V(\xi)t,\cdot)\bigr\|_{L^2}.  
\end{align*}
The first summand vanishes as $h\to0$ because the convergence in Theorem~\ref{thm:diff} is uniform in $\tau$, the second because $z\in C([0,T_*];L^2(\R))$ is uniformly continuous and $V(\xi+h)t\to V(\xi)t$ uniformly for $t\in[0,T]$. For the second term, $u_\xi\in C^1([0,T_*];L^2(\R))$ gives
\begin{align*}
    &\frac{u_\xi(V(\xi+h)t,\cdot)-u_\xi(V(\xi)t,\cdot)}{h}\\
    &=t\,\frac{V(\xi+h)-V(\xi)}{h}
    \int_0^1\partial_\tau u_\xi\bigl(V(\xi)t+\theta[V(\xi+h)-V(\xi)]t,\cdot \bigr)\,d\theta,
\end{align*}
which converges, uniformly in $t\in[0,T]$, to $tV'(\xi)\partial_\tau u_\xi(V(\xi)t,\cdot)$ by $V\in C^1(U)$ and the uniform continuity of $\partial_\tau u_\xi$ on $[0,T_*]$. Hence the parameter-to-solution map is differentiable into $C([0,T];L^2(\R))$.
\end{proof}
\begin{remark}
    Similar as before we can show that the derivative $z=\partial_\xi\rho$ is the unique solution of
\begin{equation}\label{eq:sensitivity-vmax}
\begin{cases}
\partial_tz+\partial_x\left\{
V(\xi)\left[v(\mathcal M[\rho])z
+\rho v'(\mathcal M[\rho])\mathcal M[z]\right]
+V'(\xi)\rho v(\mathcal M[\rho])
\right\}=0,\\[1mm]
z(0,x)=\partial_\xi \rho_0(x,\xi).
\end{cases}
\end{equation}
Moreover, if $\rho_0$ is independent of $\xi$, then
\[
    z(t,\cdot)
    =
    -tV'(\xi)
    \partial_x\!\left[
        \rho(t,\cdot,\xi)v(\mathcal M[\rho](t,\cdot,\xi))
    \right].
\]
\end{remark}

 \section{Polynomial Chaos Expansions for Nonlocal Traffic Flow}\label{sec:gpc}

As introduced in the previous section, we consider a probability space $(\Omega,\mathcal{F},\mathbb{P})$ with a scalar random parameter
\[
    \xi:\Omega\to I\subset\mathbb{R},
\]
which is assumed to be absolutely continuous with probability density $p_\Xi$, where $I$ is a bounded interval with $I\Subset U$. The open set $U$ is needed only for the differentiability results, all expectations are taken
over $I$.

To study the resulting stochastic models, we recall the generalized Polynomial Chaos (gPC) framework, which provides the common basis for both the non-intrusive stochastic collocation method and the intrusive stochastic Galerkin method. In gPC, the dependence of the solution on $\xi$ is approximated by orthogonal polynomials associated with the probability law of $\xi$ \cite{ernst2012convergence,pettersson2014stochastic}.

More precisely, a random field $\rho(t,x,\cdot)\in L^2_{p_\Xi}(I;V)$ can be represented by the expansion
\begin{equation}\label{eq:gPC_generic}
\rho(t,x,\xi)= \sum_{k=0}^\infty \hat{\rho}_{k}(t,x) \phi_k(\xi) 
\end{equation} 
where $\{\phi_k\}_{k\ge0}$ is a polynomial basis of $L^2_{p_\Xi}(I)$, chosen orthonormal with respect to the weighted scalar product induced by $p_\Xi$, given by
\begin{equation}
   \int_I \phi_i(\xi) \phi_j(\xi)p_\Xi(\xi) \,d\xi=\delta_{i,j}.
\end{equation}
The functions $\{ \hat{\rho}_{k}(t,x) \}_{k=0}^\infty$ denote the corresponding gPC coefficients and are given by the weighted $L^2$-projection:
\begin{equation}\label{eq:gPC0}
\hat{\rho}_{k}(t,x) = \int_I \rho(t,x,\xi) \phi_k(\xi) p_\Xi(\xi) \,d\xi.
\end{equation}
Expansion \eqref{eq:gPC_generic} is referred to as a generalized polynomial chaos expansion.\\
In practice, the infinite gPC expansion is truncated at a finite polynomial order $K$, yielding the approximation:
\begin{equation}\label{eq:truncated}
        \rho(t,x,\xi) \approx \hat{\rho}^K(t,x,\xi)= \sum_{k=0}^K \hat{\rho}_{k}(t,x) \phi_k(\xi).
    \end{equation}
The coefficients depend only on the physical variables, and the truncated expansion provides an approximation in terms of $K+1$ modes of the expansion.\\
The statistical moments of the truncated gPC approximation can be directly recovered from its coefficients. In particular, the mean is given by the 0-th mode, while the variance is determined by the remaining modes:
\begin{equation}
    \mathbb{E}[\hat{\rho}^K]=\hat{\rho}_0(t,x), \qquad \textup{Var}[\hat{\rho}^K]=\sum_{k=1}^K\hat{\rho}_k^2(t,x).
\end{equation}
These identities follow directly from the orthonormality of the polynomial basis. The convergence of the truncated gPC projection follows from the completeness of the associated orthonormal polynomial basis in $L^2_{p_\Xi}(I)$ \cite{ernst2012convergence}. In particular, if $\{\phi_k\}_{k\ge 0}$ is complete, then $\hat{\rho}^K\to \rho$ in $L^2_{p_\Xi}(I;V)$ as $K\to\infty$.\\
For the numerical experiments below we use a uniformly distributed random parameter and Legendre polynomials. In this setting the projection error can be quantified directly by classical polynomial approximation theory \cite{canuto1982approximation}.

\begin{theorem}[Legendre projection estimate, Theorem 2.3~\cite{canuto1982approximation}]\label{thm:gpc_projection}
Let $I=(-1,1)$, let $p_\Xi=1/2$, and let $V$ be a separable Hilbert space. Denote by $\Pi_K$ the $L^2_{p_\Xi}(I;V)$-orthogonal projection onto the polynomial space of degree $K\geq1$, represented in the orthonormal Legendre basis. If
\[
    \rho\in H^r(I;V), \qquad r\in\mathbb{N},\quad r\geq1,
\]
then there exists a constant $C_r>0$, independent of $K$ and $\rho$, such that
\begin{equation}\label{eq:legendre-projection-rate}
    \|\rho-\Pi_K\rho\|_{L^2_{p_\Xi}(I;V)}
    \leq C_r K^{-r}\|\rho\|_{H^r(I;V)}.
\end{equation}
In particular, for $\hat\rho^K=\Pi_K\rho$, the gPC truncation error is algebraically controlled by the Sobolev regularity of the parameter-to-solution map.
\end{theorem}

\begin{remark}
\label{rem:gpc-rates}
By estimate~\eqref{eq:legendre-projection-rate} finite $H^r$-regularity yields a rate of order $K^{-r}$. If $\rho\in H^r(I;V)$ for every $r$, the error decays faster than any power of $K$; if $\rho$ is analytic, classical Legendre approximation theory yields exponential decay of the projection error \cite{canuto1982approximation,Gottlieb2001}. We refer to the latter as spectral convergence. If the assumptions of Theorem~\ref{thm:diff} hold on an open set $U\supset[-1,1]$, the coefficients of the sensitivity equation~\eqref{eq:sensitivity} are bounded uniformly in $\xi\in[-1,1]$ and applying Theorem~\ref{thm:diff} together with~\eqref{eq:linearized-L2-estimate} yields $\rho(t)\in H^1(I;L^2(\mathbb{R}))$ and hence the algebraic rate $\mathcal{O}(K^{-1})$. However, this does not imply spectral convergence.
\end{remark}

Let $w^K$ denote a computable approximation in the same finite-dimensional gPC space. Then, the total error can be decomposed by means of the triangle inequality. Let $\rho\in L^2_{p_\Xi}(I;V)$, where $V$ denotes the physical solution space, and let $\hat{\rho}^K$ be the truncated gPC projection defined by \eqref{eq:truncated} and \eqref{eq:gPC0}.\\
    Then
    \begin{equation}\label{eq:trian}
     \| \rho-w^K\|_{L^2_{p_\Xi}(I;V)} \le \| \rho - \hat{\rho}^K\|_{L^2_{p_\Xi}(I;V)}+\|\hat{\rho}^K-w^K\|_{L^2_{p_\Xi}(I;V)}.
    \end{equation}
The first term on the right-hand side is precisely the gPC projection error and is controlled by Theorem~\ref{thm:gpc_projection} in the Legendre setting. The second term measures the discrepancy between the exact truncated projection and the actually computed approximation, called \textit{consistency} or \textit{aliasing error} \cite{xiu2007efficient}. Consequently, the convergence rate of a fully discrete stochastic Galerkin or stochastic collocation method is not determined by the projection rate alone, the second term must also be controlled. Related space--stochastic error decompositions and a posteriori estimates for random scalar conservation laws are developed in \cite{giesselmannMeyerRohde2020}.

\subsection{Stochastic Galerkin and Stochastic Collocation methods}
To approximate the truncated gPC expansion, stochastic Galerkin or stochastic collocation methods can be used. Although both methods rely on the same truncated gPC representation, they differ fundamentally in the way the coefficients are computed. In the stochastic Galerkin method, the gPC ansatz is substituted into the governing equations and the coefficients are determined by a projection onto the polynomial basis, which leads to a coupled deterministic system. In the stochastic collocation method, instead, the coefficients are recovered from pointwise evaluations of the deterministic problem at suitably chosen nodes in the stochastic space, typically through interpolation or quadrature formulas.

\subsubsection{Stochastic collocation}
The integral for evaluating the expansion coefficients is replaced by an appropriate Gauss quadrature $\mathcal{U}^{N_q}$, defined by the set $\{\xi_n,\omega_n \}_{n=1}^{N_q}$ of $N_q$ collocation points $\xi_n$ and corresponding weights $\omega_n$:
\begin{equation}\label{eq:coeff_collocation}
    \hat{\rho}_k(t,x) \approx \mathcal{U}^{N_q}[\rho^d(t,x,\xi)\phi_k(\xi)] = \sum_{n=1}^{N_q} \rho^d (t,x,\xi_n)\phi_k(\xi_n)\omega_n \quad k=0,\dots,K,
\end{equation}
where $\rho^d(t,x,\xi_n), \ n=1,\dots,N_q$ is the \textit{deterministic} solution of the partial differential equation for a fixed value $\xi_n$.  
{Consistently with the gPC case, the expected value is the $0$-th mode of the expansion. Since $\phi_0\equiv 1$, its pseudo-spectral approximation reduces to applying the quadrature rule directly to the nodal values:}
\begin{equation}
    \mathbb{E}[\rho]=\int_I \rho(t,x,\xi)p_\Xi(\xi) d\xi \approx \sum_{n=1}^{N_q} \rho^d (t,x,\xi_n)\omega_n,  
\end{equation}
{where the weights $\omega_n$ are normalized with respect to $p_\Xi$.}
This approximation converges whenever the quadrature rule $\mathcal{U}^{N_q}$ converges for the integrand $\rho(t,x,\cdot)$.

\subsubsection{Stochastic Galerkin}
In the stochastic Galerkin setting, the coefficients are not reconstructed from sampled realizations of the solution. Instead, the truncated gPC expansion is inserted directly into the stochastic governing equations, and the residual is required to be orthogonal to the polynomial approximation space. 
This Galerkin projection leads to a coupled deterministic system for the modes $\hat{\rho}_k(t,x)$, which represent the expansion coefficients associated with the basis functions $\phi_k(\xi)$.  
These modes are determined by the resulting Galerkin system and, since the flux is
nonlinear, in general differ from the projection coefficients~\eqref{eq:gPC0} of the exact
solution for $t>0$; only the initial modes coincide with the projection of $\rho_0$.
The difference is the second term in~\eqref{eq:trian}.

Since the stochastic Galerkin formulation depends strongly on the structure of the specific governing equation, we now derive the projected system for the nonlocal traffic model. Hyperbolicity-preserving and symmetrized stochastic Galerkin formulations for local hyperbolic systems have been studied extensively; see, among others, \cite{gersterHertySikstel2019,gersterHerty2020,gersterHertyIacomini2021,meghaichiXing2026}. 
Since $\mathcal M$ is linear and does not depend on $\xi$, it acts modewise on
the truncated expansion:
\begin{equation}\label{eq:M-modewise}
    m^K:=\mathcal M[\hat\rho^K]
    =\mathcal M\Bigl[\sum_{k=0}^K\hat\rho_k\phi_k\Bigr]
    =\sum_{k=0}^K\mathcal M[\hat\rho_k]\,\phi_k .
\end{equation}
The resulting system can be split into two parts: a symmetric hyperbolic principal part with nonlocal coefficients and a nonlocal zeroth-order term that contains no spatial derivatives of the modes.
For a vector of Galerkin coefficients $\mathbf u=(u_0,\ldots,u_K)^T$ we write
\[
    \|\mathbf u\|_{L^2}^2:=\sum_{k=0}^K\|u_k\|_{L^2}^2,
    \qquad
    \|\mathbf u\|_{L^\infty}:=\operatorname*{ess\,sup}_{x}\|\mathbf u(x)\|_2.
\]
\begin{lemma}[Structure of the stochastic Galerkin system]\label{lem:sg-structure}
Let $\{\phi_k\}_{k=0}^K$ be orthonormal in $L^2_{p_\Xi}(I)$, let $v\in C^1(\R)$ be an extension of the velocity function from Assumption \ref{as:main}, and
let $\boldsymbol{\hat\rho}=(\hat\rho_0,\ldots,\hat\rho_K)^T$ be sufficiently
regular. Then the stochastic Galerkin system
\begin{equation}\label{eq:SG-conservative}
    \partial_t\hat\rho_k
    +\partial_x\mathbb E\bigl[\hat\rho^K v(m^K)\phi_k\bigr]=0,
    \qquad k=0,\ldots,K,
\end{equation}
can be written in the quasilinear form
\begin{equation}\label{eq:SG-quasilinear}
    \partial_t\boldsymbol{\hat\rho}
    +A[\boldsymbol{\hat\rho}]\,\partial_x\boldsymbol{\hat\rho}
    +\mathcal N[\boldsymbol{\hat\rho}]=0,
\end{equation}
with
\begin{equation}\label{eq:SG-A-N}
    A_{ki}[\boldsymbol{\hat\rho}]
    =\mathbb E\bigl[v(m^K)\phi_k\phi_i\bigr],
    \qquad
    \mathcal N_k[\boldsymbol{\hat\rho}]
    =\mathbb E\bigl[\hat\rho^K v'(m^K)\,\partial_x m^K\phi_k\bigr].
\end{equation}
Moreover:
\begin{enumerate}
    \item[(i)] $A[\boldsymbol{\hat\rho}]$ is symmetric; hence the principal part of
    \eqref{eq:SG-quasilinear} is symmetric hyperbolic.
    \item[(ii)] If, for a fixed $(t,x)$,
    \begin{equation}\label{eq:v-range}
        v_{\min}\leq v\bigl(m^K(t,x,\xi)\bigr)\leq v_{\max}
        \qquad\text{for $p_\Xi$-a.e. }\xi,
    \end{equation}
    then all eigenvalues of $A[\boldsymbol{\hat\rho}](t,x)$ lie in
    $[v_{\min},v_{\max}]$. That is, the characteristic speeds lie in the
    range of $v(m^K)$.
\end{enumerate}
\end{lemma}

\begin{proof}
By the chain rule,
\[
    \partial_x\mathbb E\bigl[\hat\rho^K v(m^K)\phi_k\bigr]
    =\mathbb E\bigl[(\partial_x\hat\rho^K)\,v(m^K)\phi_k\bigr]
    +\mathbb E\bigl[\hat\rho^K v'(m^K)\,\partial_x m^K\phi_k\bigr].
\]
Since $\partial_x\hat\rho^K=\sum_{i}(\partial_x\hat\rho_i)\phi_i$, the first
term equals $\sum_i A_{ki}\,\partial_x\hat\rho_i$, which gives
\eqref{eq:SG-quasilinear}--\eqref{eq:SG-A-N}. Symmetry is immediate from
$A_{ki}=\mathbb E[v(m^K)\phi_k\phi_i]=A_{ik}$.\\
For $(ii)$, let $c\in\mathbb R^{K+1}$ and $q:=\sum_i c_i\phi_i$. By
orthonormality, $\mathbb E[q^2]=\|c\|_2^2$, and
\[
    c^TAc=\mathbb E\bigl[v(m^K)\,q^2\bigr].
\]
Hence \eqref{eq:v-range} gives $v_{\min}\|c\|_2^2\leq c^TAc\leq v_{\max}\|c\|_2^2$, and
the claim follows from the Rayleigh quotient for the
eigenvalues of a symmetric matrix.
\end{proof}

\begin{lemma}[Bound on the nonlocal zeroth-order term]\label{lem:sg-N-bound}
Assume the setting of Lemma~\ref{lem:sg-structure} and additionally that $v'$ is bounded on $\R$.
Let
\[
    \gamma_{ijk}:=\mathbb E\bigl[|\phi_i\phi_j\phi_k|\bigr]<\infty,
    \qquad
    L_v:=\operatorname*{ess\,sup}_{(t,x,\xi)}\bigl|v'\bigl(m^K(t,x,\xi)\bigr)\bigr|<\infty .
\]
Then
\begin{equation}\label{eq:N-L2}
    \|\mathcal N[\boldsymbol{\hat\rho}]\|_{L^2}
    \leq C_{K,W}\,L_v\,
    \|\boldsymbol{\hat\rho}\|_{L^\infty}
    \|\boldsymbol{\hat\rho}\|_{L^2},
    \qquad
C_{K,W}:=C_W\Bigl(\sum_{k=0}^K\Bigl(\sum_{i,j=0}^K\gamma_{ijk}\Bigr)^2\Bigr)^{1/2},
\end{equation}
where $C_W$ is given in Lemma~\ref{lem:nonlocal_operator}.
\end{lemma}
\begin{proof}
Inserting the expansions of $\hat\rho^K$ and $\partial_x m^K$ into
\eqref{eq:SG-A-N} gives
\[
    |\mathcal N_k(x)|
    \leq L_v\sum_{i,j=0}^K\gamma_{ijk}\,
    |\hat\rho_i(x)|\,\bigl|\partial_x\mathcal M[\hat\rho_j](x)\bigr|.
\]
By Lemma~\ref{lem:nonlocal_operator},
$\|\partial_x\mathcal M[\hat\rho_j]\|_{L^2}\leq C_W\|\hat\rho_j\|_{L^2}$, so
\[
    \|\mathcal N_k\|_{L^2}
    \leq C_W L_v\Bigl(\sum_{i,j=0}^K\gamma_{ijk}\Bigr)
    \|\boldsymbol{\hat\rho}\|_{L^\infty}\|\boldsymbol{\hat\rho}\|_{L^2}.
\]
Summing the squares over $k$ yields \eqref{eq:N-L2}. 
\end{proof}
\begin{remark}
For Legendre polynomials the assumption
\[
    \gamma_{ijk}:=\mathbb E\bigl[|\phi_i\phi_j\phi_k|\bigr]<\infty
\]
holds automatically, since all $\phi_k$ are bounded on $I$.
\end{remark}
The same structure yields a conditional $L^2$ estimate.
\begin{corollary}[$L^2$ conditional estimate]\label{cor:sg-energy}
Assume the hypotheses of Lemmas~\ref{lem:sg-structure}
and~\ref{lem:sg-N-bound}. Let $\boldsymbol{\hat\rho}\in C([0,T];H^1)\cap C^1([0,T];L^2)$ be a
solution of \eqref{eq:SG-conservative} on $[0,T]$.  
Then
\begin{equation}\label{eq:sg-energy}
    \|\boldsymbol{\hat\rho}(t)\|_{L^2}
    \leq
    \exp\Bigl(\tfrac12\,\widetilde C_{K,W}\,L_v\int_0^t
    \|\boldsymbol{\hat\rho}(s)\|_{L^\infty}\,ds\Bigr)
    \|\boldsymbol{\hat\rho}(0)\|_{L^2},
    \qquad
    \widetilde C_{K,W}:=C_W\sum_{i,\ell,j=0}^K\gamma_{i\ell j}.
\end{equation}
\end{corollary}
\begin{proof}
Multiply the $k$-th equation of \eqref{eq:SG-conservative} by $\hat\rho_k$,
sum over $k$ and integrate in space. Since
$\sum_{k=0}^K\hat\rho_k\phi_k=\hat\rho^K$,
\begin{align*}
  \frac12\frac{ d}{ dt}\|\boldsymbol{\hat\rho}(t)\|_{L^2}^2
  &= \sum_{k=0}^K\int_{\mathbb{R}}\hat\rho_k\,\partial_t\hat\rho_k\,\mathrm dx\\
  &= -\sum_{k=0}^K\int_{\mathbb{R}}\hat\rho_k\,
     \partial_x\mathbb{E}\big[\hat\rho^K v(m^K)\,\phi_k\big]\,\mathrm dx\\
  &= -\sum_{k=0}^K\int_{\mathbb{R}}
     \mathbb{E}\Big[\hat\rho_k\phi_k\,\partial_x\big(\hat\rho^K v(m^K)\big)\Big]\,\mathrm dx\\
  &= -\int_{\mathbb{R}}
     \mathbb{E}\Big[\Big(\sum_{k=0}^K\hat\rho_k\phi_k\Big)\,
     \partial_x\big(\hat\rho^K v(m^K)\big)\Big]\,\mathrm dx\\
  &= -\int_{\mathbb{R}}
     \mathbb{E}\Big[\hat\rho^K\,\partial_x\big(\hat\rho^K v(m^K)\big)\Big]\,\mathrm dx\\
  &= -\int_{\mathbb{R}}
     \mathbb{E}\Big[v(m^K)\,\hat\rho^K\,\partial_x\hat\rho^K
       +(\hat\rho^K)^2\,v'(m^K)\,\partial_x m^K\Big]\,\mathrm dx .
\end{align*}
Integrating by parts in the first term,
$\int v(m^K)\,\hat\rho^K\partial_x\hat\rho^K\,dx
=-\tfrac12\int(\hat\rho^K)^2v'(m^K)\,\partial_x m^K\,dx$, which gives the
identity
\begin{equation}\label{eq:sg-energy-identity}
    \frac{d}{dt}\|\boldsymbol{\hat\rho}\|_{L^2}^2
    =-\int_{\mathbb R}\mathbb E\Bigl[
       (\hat\rho^K)^2v'(m^K)\,\partial_x m^K
       \Bigr]dx.
\end{equation}
Expanding the integrand and using Lemma~\ref{lem:nonlocal_operator},
\[
    \frac{d}{dt}\|\boldsymbol{\hat\rho}\|_{L^2}^2
    \leq L_v\sum_{i,\ell,j=0}^K\gamma_{i\ell j}
    \|\hat\rho_i\|_{L^\infty}\|\hat\rho_\ell\|_{L^2}
    \bigl\|\partial_x\mathcal M[\hat\rho_j]\bigr\|_{L^2}
    \leq \widetilde C_{K,W}L_v
    \|\boldsymbol{\hat\rho}\|_{L^\infty}\|\boldsymbol{\hat\rho}\|_{L^2}^2 .
\]
Gr\"onwall's inequality applied to $\|\boldsymbol{\hat\rho}\|_{L^2}^2$ and
taking square roots gives \eqref{eq:sg-energy}.
\end{proof}

\begin{remark}[Scope of the estimate]\label{rem:sg-energy-scope}
Corollary~\ref{cor:sg-energy} is a conditional bound. By itself, it does not
establish existence or uniqueness of solutions of the nonlinear stochastic
Galerkin system. Since the principal part is symmetric hyperbolic and
$\mathcal N$ contains no derivatives of the modes, local-in-time well-posedness
of smooth solutions is expected by adapting the classical theory of quasilinear
symmetric hyperbolic systems, under suitable smoothness assumptions on
$v$ and the kernel $W$. We also note that the constants $C_{K,W}$ and
$\widetilde C_{K,W}$ depend on $K$, so the estimates are not uniform in the
truncation order. Positivity and preservation of the physical density range
are, in general, not inherited by the Galerkin system; these questions are
beyond the scope of this work.
\end{remark}

We close this section by showing an explicit example of the Galerkin system for Greenshields' velocity law.
\begin{example}[Stochastic Galerkin system for Greenshields' law]\label{ex:sg-greenshields}
Let $v(r)=1-r$, so that $L_v=1$. We define the products
\begin{equation}\label{eq:triple-product}
    c_{ijk}:=\mathbb E[\phi_i\phi_j\phi_k]
=\int_I\phi_i(\xi)\phi_j(\xi)\phi_k(\xi)\,p_\Xi(\xi)\,d\xi .
\end{equation}
Then the $k$-th projected flux is
\begin{equation}\label{eq:greenshields-flux}
    F_k
    =\mathbb E\bigl[\hat\rho^K(1-m^K)\phi_k\bigr]
    =\hat\rho_k-\sum_{i,j=0}^Kc_{ijk}\,\hat\rho_i\,\mathcal M[\hat\rho_j].
\end{equation}
With $C_k:=(c_{ijk})_{i,j=0}^K$, the system reads
\begin{equation}\label{eq:greenshields-SG}
    \partial_t\hat\rho_k
    +\partial_x\Bigl(
    \hat\rho_k-\boldsymbol{\hat\rho}^{T}C_k\,\mathcal M[\boldsymbol{\hat\rho}]
    \Bigr)=0,
    \qquad k=0,\ldots,K,
\end{equation}
with principal matrix and nonlocal term
\begin{equation}\label{eq:greenshields-A-N}
    A_{ki}=\delta_{ki}-\sum_{j=0}^Kc_{ijk}\,\mathcal M[\hat\rho_j],
    \qquad
    \mathcal N_k=-\sum_{i,j=0}^Kc_{ijk}\,\hat\rho_i\,\partial_x\mathcal M[\hat\rho_j].
\end{equation}
Since $c_{ijk}$ is invariant under permutations of its indices, the symmetry
of $A$ is explicit.
\end{example}

\section{Numerical experiments}\label{sec:numerics}

The purpose of this section is to investigate numerically how stochastic regularity is reflected in the convergence of the stochastic Galerkin (SG) and stochastic collocation (SC) approximations. In particular, the experiments distinguish between smooth and nonsmooth dependence on the random parameter and investigate the influence of the nonlocal interaction length.

\subsection{Numerical Methods}
Since for equation \eqref{eq:NLtraffic} no closed-form solutions are available in general, numerical methods are essential. 
Such schemes are now well-understood and have been studied extensively. 
In particular, several works have investigated finite volume approximations of nonlocal conservation laws and their convergence for specific equations \cite{blandin2016well,ACG15,aggarwal2024well,huang2024asymptotic,aggarwal2024accuracy,aggarwal2025error,burger2023hilliges,friedrich2018godunov,friedrich2020onetoone,aggarwal2025convergence,chiarello2018global,beckers2026monotone}. 
These schemes typically rely on monotone numerical fluxes combined with an approximation of the nonlocal term; as a result, entire classes of numerical schemes are now known \cite{huang2024asymptotic,aggarwal2024accuracy,beckers2026monotone,friedrich2023numerical}. 
Furthermore, first-order error estimates \cite{aggarwal2024well,aggarwal2024accuracy,aggarwal2025convergence,beckers2026monotone} have been established, providing rates similar to those in the local case.  
Recently, asymptotic compatibility with respect to the singular limit has also been proven \cite{de2025asymptotically,huang2024asymptotic}.  
Applying these schemes to the nonlocal equation allows for a numerical approximation of the polynomial chaos expansion, with the respective approximation error given by the specific numerical scheme using the stochastic collocation method. Due to the strong coupling of the Galerkin system, the convergence theory does not cover the stochastic Galerkin method. 

\subsection{Test Setting}
We consider the nonlocal traffic flow model with Greenshields' velocity law and uncertain initial data,
\begin{equation}\label{eq:num-model}
    \partial_t\rho + \partial_x\bigl(\rho(1-\mathcal M[\rho])\bigr) = 0,
    \qquad \rho(0,x,\xi)=\rho_0(x,\xi),
\end{equation}
where $\mathcal{M}[\rho] = W_\eta*\rho$ and the interaction kernel $W_\eta$ is given by
\begin{equation}\label{eq:num-kernel}
    W_\eta(s)=\frac{3}{2\eta^3}(\eta^2-s^2)\,\mathbf 1_{[0,\eta]}(s),
    \qquad \eta=0.1.
\end{equation}
The random parameter is uniformly distributed, $\xi\sim\mathcal U[-1,1]$, with density $p_\Xi=1/2$. Consistently with Section~\ref{sec:gpc}, the stochastic basis is the orthonormal Legendre basis with respect to this probability measure; equivalently, if $P_k$ denotes the classical Legendre polynomial, then
\[
    \phi_k(\xi)=\sqrt{2k+1}\,P_k(\xi).
\]
The smooth test case uses
\begin{equation}\label{eq:num-initial-smooth}
    \rho_0(x,\xi)=0.25\,\xi\sin(2\pi x)+0.5.
\end{equation}
The initial datum is affine and therefore analytic with respect to the random parameter $\xi$. Thus, all higher modes are generated entirely by the nonlinear dynamics. The analysis in Section~\ref{sec:regularity} guarantees first-order parametric differentiability but does not establish preservation of analyticity for positive times. The experiments below therefore investigate whether the solution retains sufficiently high stochastic regularity to produce rapid convergence of the gPC discretizations.

\subsection{Numerical setup}
The physical domain is $D=[0,1]$ with periodic boundary conditions. We use $N_x=200$ uniform cells, hence $\Delta x=5\times10^{-3}$, and integrate up to $T=2$ with $\Delta t=5\times10^{-3}$. Thus
\[
    \lambda:=\frac{\Delta t}{\Delta x}=1.
\]
Let $\mathcal M_\Delta$ denote the discrete forward-looking convolution used in the implementation. It is applied modewise in the stochastic Galerkin discretization. In particular, for Greenshields' law the discrete modal flux at cell $i$ is
\begin{equation}\label{eq:discrete-SG-flux}
    F_{k,i}^n
    =\hat\rho_{k,i}^n
    -\sum_{r,s=0}^K c_{rsk}\,\hat\rho_{r,i}^n
       \bigl(\mathcal M_\Delta[\hat\rho_s^n]\bigr)_i,
    \qquad k=0,\ldots,K,
\end{equation}
where $c_{rsk}=\mathbb E[\phi_r\phi_s\phi_k]$. The Lax--Friedrichs update used for the Galerkin modes is
\begin{equation}\label{eq:LF-SG}
    \hat\rho_{k,i}^{n+1}
    =\frac{\hat\rho_{k,i-1}^{n}+\hat\rho_{k,i+1}^{n}}{2}
    -\frac{\lambda}{2}\left(F_{k,i+1}^{n}-F_{k,i-1}^{n}\right).
\end{equation}
The nonlocal term $\mathcal{M}_\Delta$ is computed as the discrete weighted sum over cells where the weights are precomputed by integrating the kernel. In the experiments $\eta/\Delta x$ is an integer, therefore the discrete kernel covers the interaction range exactly. 

\begin{remark}[Characteristic speeds and CFL condition]\label{rem:cfl-realizability}
Lemma~\ref{lem:sg-structure} shows that the characteristic speeds of the principal part lie in the essential range of $v(m^K)$. Thus, an unbounded polynomial basis does not by itself imply an infinite characteristic speed: if $v$ is globally bounded, then the eigenvalues of $A$ remain bounded. For a velocity law such as Greenshields' law, $v(r)=1-r$, $v$ is not globally bounded and a truncated gPC reconstruction need not remain in the physical density interval. 
\end{remark}

For the stochastic collocation method, the deterministic nonlocal equation is solved at the selected collocation points and the stochastic moments are reconstructed by Gauss-Legendre quadrature where the weights are normalized by $p_\Xi=1/2$. 
In particular, the deterministic equation is solved at each collocation point with the same Lax--Friedrichs scheme, i.e.\ \eqref{eq:LF-SG} with $K=0$, see e.g.\ \cite{amorim2015numerical} for a similar scheme and its convergence.
The triple products for the stochastic Galerkin method are computed in the same way using 200 quadrature points.

For the convergence plots, the natural discrete spatial $L^2$ error of the mean is
\begin{equation}\label{eq:num-error-mean}
    E_{\mathrm{mean}}
    :=\left(\Delta x\sum_{i=1}^{N_x}
    \left|\bar\rho_i-\bar\rho_{\mathrm{ref},i}\right|^2\right)^{1/2},
\end{equation}
with an analogous definition for the variance. Here $\bar\rho$ denotes the computed mean and $\bar\rho_{\mathrm{ref}}$ the reference mean. In the examples we compare the convergence to a reference solution given by the corresponding higher-degree stochastic Galerkin solution using $K=20$ Galerkin modes. The $L^2$ error is computed at terminal time $T$.

\begin{figure}[htb!]
    \begin{subfigure}{0.5\textwidth}
    \includegraphics[width=\linewidth]{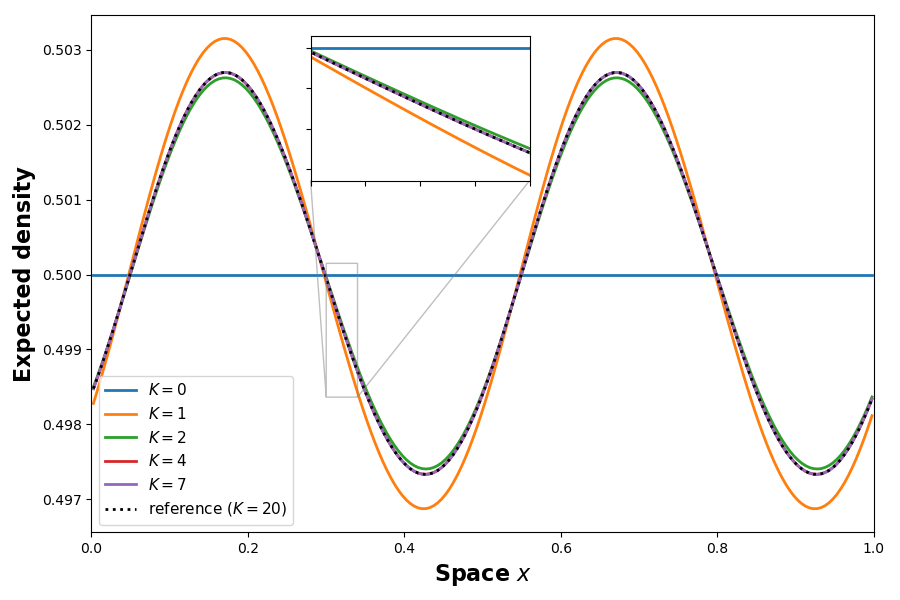}
    \caption{Mean for different polynomial degrees $K$}
    \label{sG:mean}
    \end{subfigure}\hfil 
    \begin{subfigure}{0.5\textwidth}
    \includegraphics[width=\linewidth]{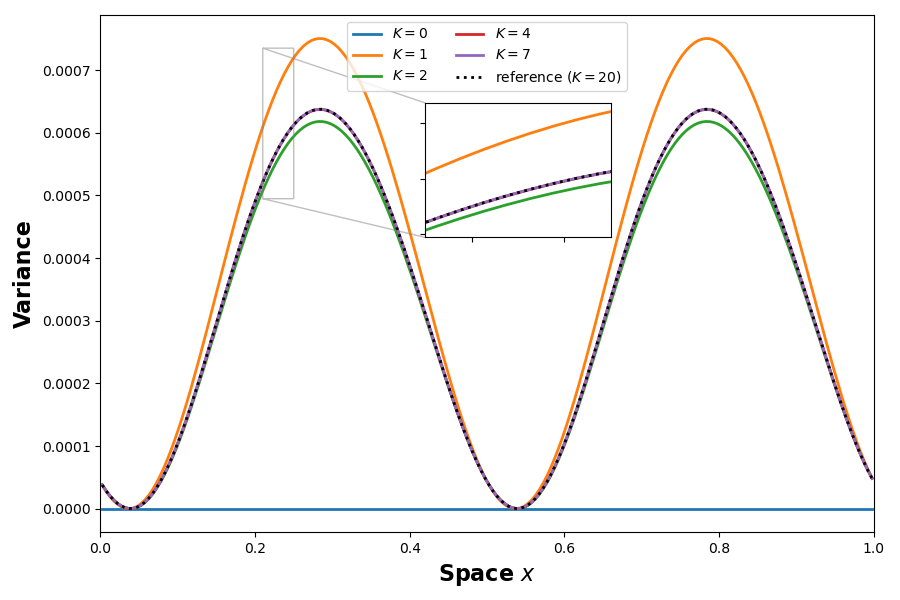}
    \caption{Variance for different polynomial degrees $K$}
    \label{sG:var}
    \end{subfigure}\hfil
    \caption{Stochastic Galerkin approximations of the mean and variance for different polynomial degrees. }
    \label{fig:sg-moments}
\end{figure}

\begin{figure}[htb!]
    \centering
    \begin{subfigure}{0.48\textwidth}
        \includegraphics[width=\linewidth]{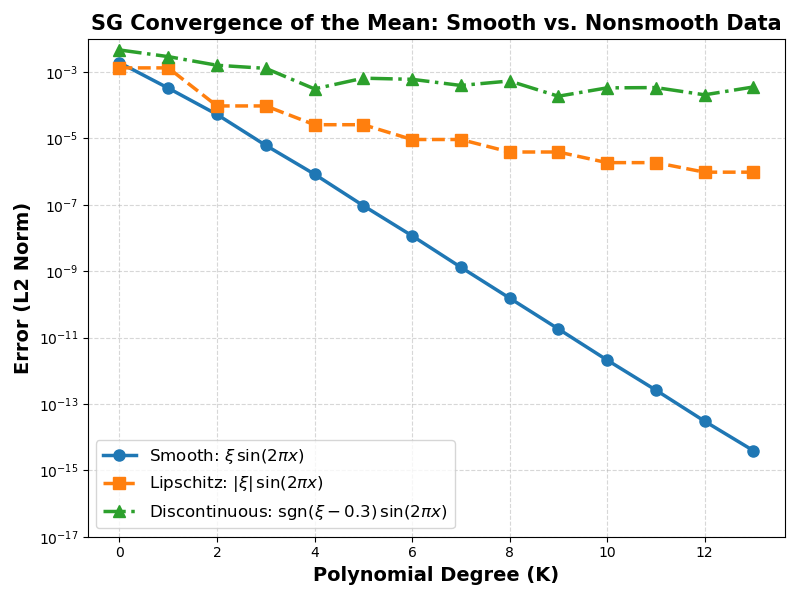}
        \caption{Stochastic Galerkin convergence of the mean for smooth and nonsmooth initial data}
        \label{nonsmooth:convergence_sg}
    \end{subfigure}\hfill
     \begin{subfigure}{0.48\textwidth}
        \includegraphics[width=\linewidth]{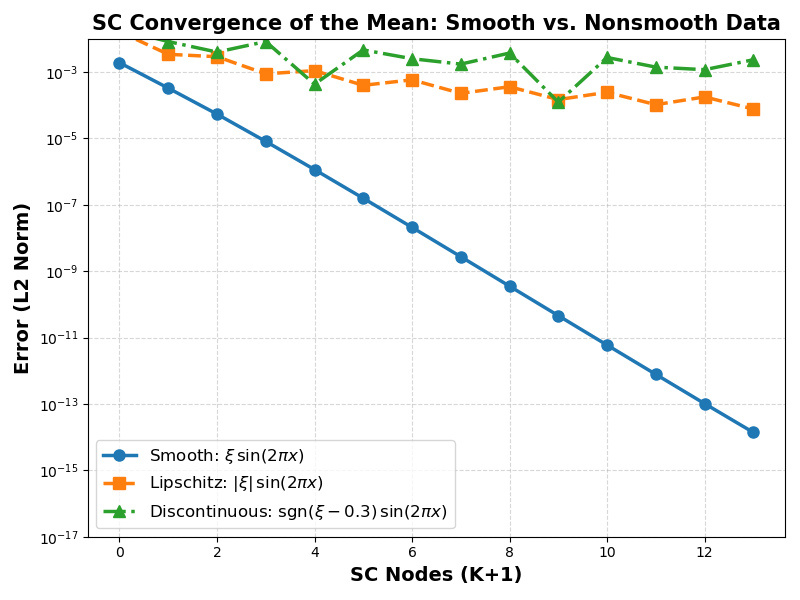}
        \caption{Stochastic collocation convergence of the mean for smooth and nonsmooth initial data}
        \label{nonsmooth:convergence_collocation}
    \end{subfigure}      
    \caption{Convergence of the stochastic discretization for the mean for smooth and nonsmooth initial data.}
    \label{fig:stochastic-convergence}
\end{figure}

\begin{figure}[htb!]
    \centering
    \begin{subfigure}{0.48\textwidth}
        \includegraphics[width=\linewidth]{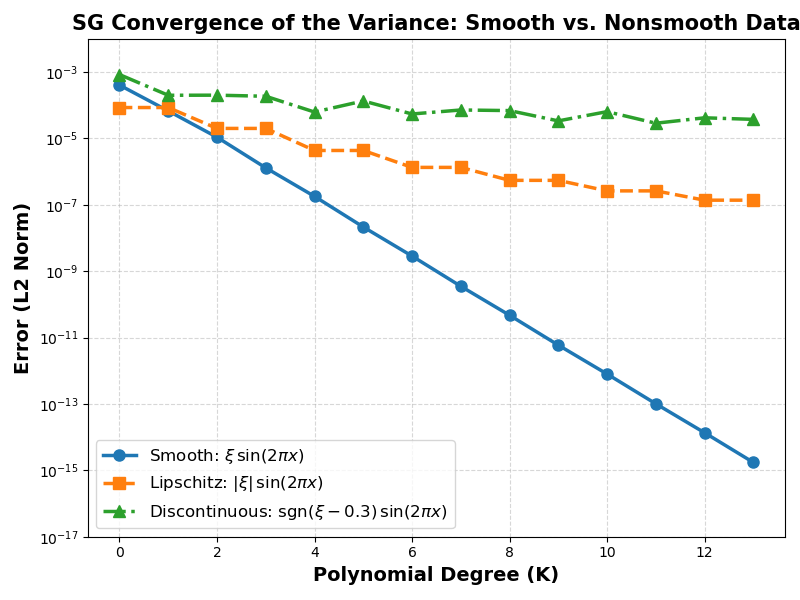}
        \caption{Stochastic Galerkin convergence of the variance for smooth and nonsmooth initial data}
        \label{nonsmooth:var_convergence_sg}
    \end{subfigure}\hfill
     \begin{subfigure}{0.48\textwidth}
        \includegraphics[width=\linewidth]{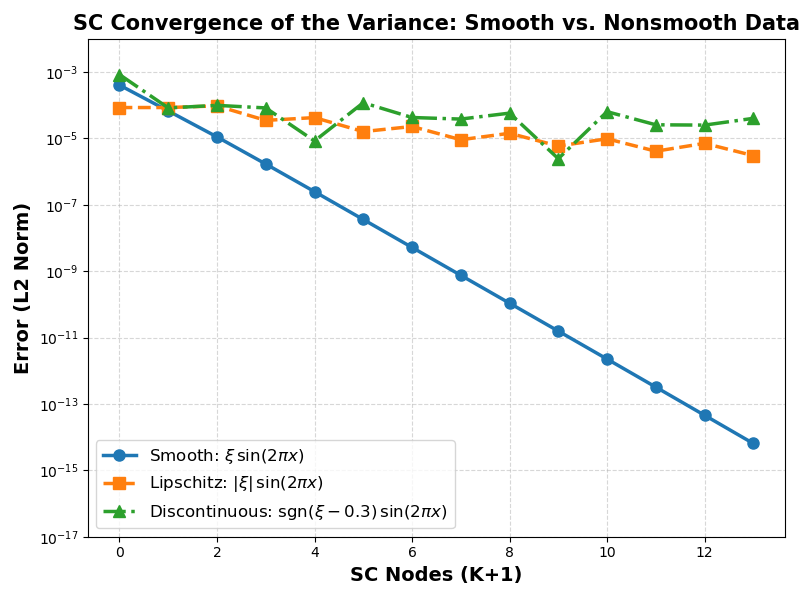}
        \caption{Stochastic collocation convergence of the variance for smooth and nonsmooth initial data}
        \label{nonsmooth:var_convergence_collocation}
    \end{subfigure}      
    \caption{Convergence of the stochastic discretization for the variance for smooth and nonsmooth initial data.}
    \label{fig:var_stochastic-convergence}
\end{figure}

The stochastic Galerkin method approximates the mean and variance, shown in Figure~\ref{fig:sg-moments}, accurately already for a small number of Galerkin modes. The convergence curves in Figure~\ref{fig:stochastic-convergence} and~\ref{fig:var_stochastic-convergence} exhibit rapid decay over the resolved range for the mean and the variance. This behaviour is consistent with high stochastic regularity.

\begin{figure}[htb!]
    \begin{subfigure}{0.5\textwidth}
    \includegraphics[width=\linewidth]{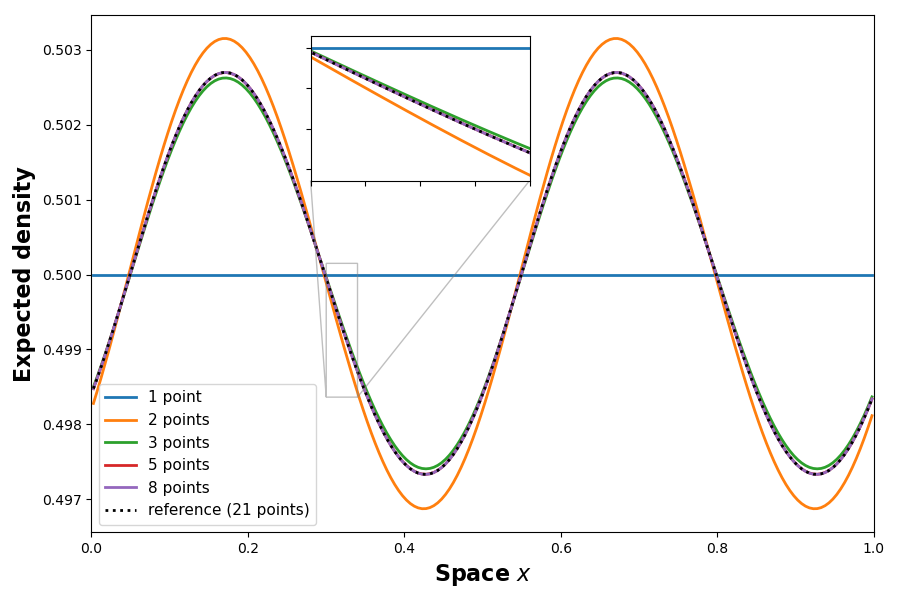}
    \caption{Mean for different $N_q$}
    \label{sC:mean}
    \end{subfigure}\hfil
    \begin{subfigure}{0.5\textwidth}
    \includegraphics[width=\linewidth]{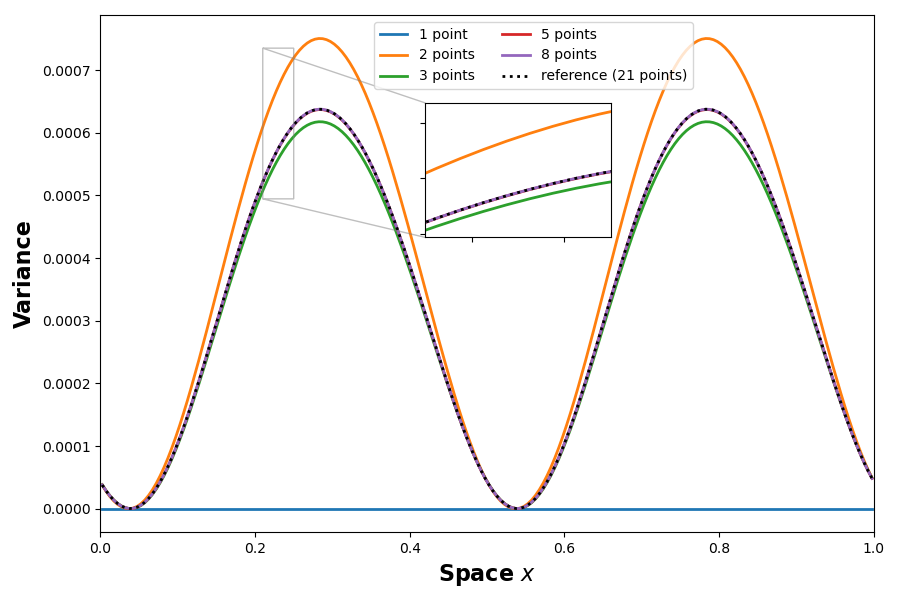}
    \caption{Variance for different $N_q$}
    \label{sC:var}
    \end{subfigure}\hfil
    \caption{Stochastic collocation approximations of the mean and variance for different numbers of quadrature points.}
    \label{fig:sc-moments}
\end{figure}

A similar behaviour is observed for the stochastic collocation method. Only a few quadrature points are needed to approximate the mean and variance in Figure~\ref{fig:sc-moments}. The convergence curve in Figure~\ref{fig:stochastic-convergence} again shows the rapid error decay for the mean, the same can be observed when approximating the variance in Figure~\ref{fig:var_stochastic-convergence}.

\paragraph{Nonsmooth initial data} For nonsmooth initial data the rate of convergence decreases. 
Let $\tilde{\rho}_0,\, \rho_0^{\text{jump}}$ be given by 
\begin{align*}
\tilde{\rho}_0&=0.25\,|\xi|\sin{(2\pi x)}+0.5\quad\text{and}\quad
\rho^{\text{jump}}_0=0.25\,\text{sgn}(\xi-0.3)\sin{(2\pi x)}+0.5.
\end{align*}
Compared with the original $\rho_0$, the maps $\xi\mapsto\tilde\rho_0(\cdot,\xi)$ and $\xi\mapsto\rho^{\text{jump}}_0(\cdot,\xi)$ are not differentiable/continuous at $\xi=0$/$\xi=0.3$ and hence have limited Sobolev regularity already at the initial time. By Theorem~\ref{thm:gpc_projection} the convergence rate for the corresponding polynomial projection depends on the regularity in the random parameter. Consistently, Figure~\ref{fig:stochastic-convergence} shows a substantially slower decay of the stochastic error. {For the discontinuous initial datum the solution takes only two values, so the reference mean
is computed exactly from two deterministic runs weighted with the probabilities $P(\xi<0.3)=0.65$ and $P(\xi>0.3)=0.35$.} We note that the discontinuous cases illustrate the regularity principle,
but are not covered by Theorem \ref{thm:gpc_projection}.

\begin{figure}[htb!]
    \centering 

    \begin{subfigure}{0.45\textwidth}
        \includegraphics[width=\linewidth]{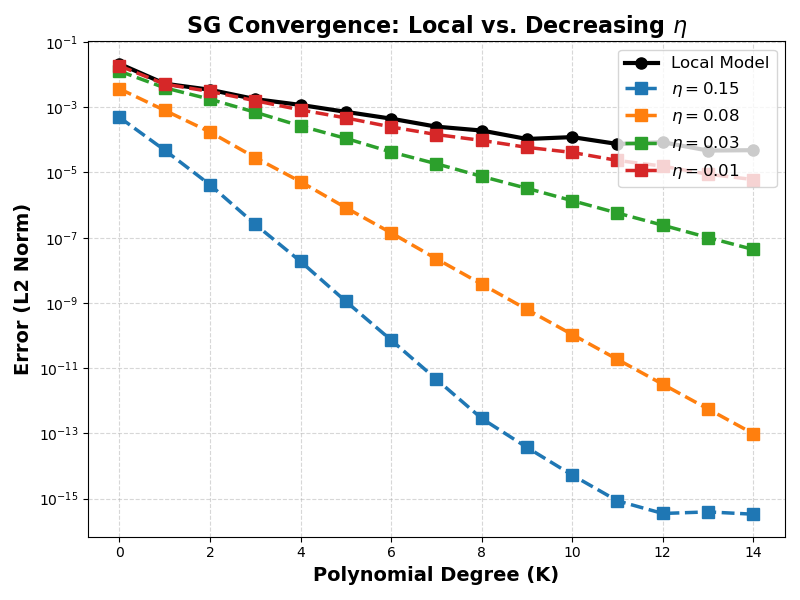}
        \caption{Stochastic Galerkin convergence to mean for smooth initial data and decreasing $\eta$\\}
        \label{nonloc:conv ergence}
    \end{subfigure}\hfill 
    \begin{subfigure}{0.45\textwidth}
        \includegraphics[width=\linewidth]{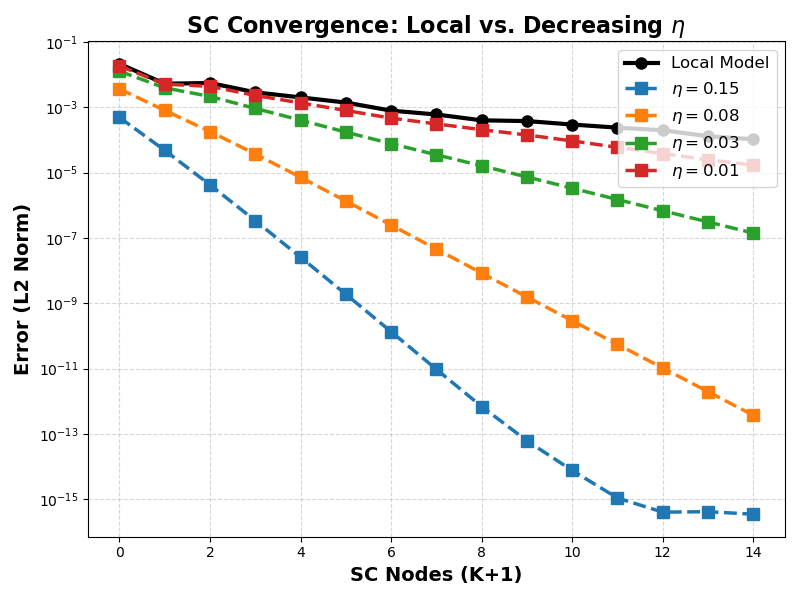}
        \caption{Stochastic collocation convergence to mean for smooth initial data and decreasing $\eta$}
        \label{nonloc:discontinuous_1}
    \end{subfigure}    
      
    \caption{Influence of the interaction length on the stochastic convergence behaviour, compared with the corresponding local computation.}
    \label{fig:interaction-length}
\end{figure}

\paragraph{Influence of the interaction length and comparison with the local model} Figure~\ref{fig:interaction-length} compares the stochastic convergence curves for several interaction lengths $\eta$ together with the corresponding local convergence. {The local model is given by 
\begin{align*}
    \partial_t \rho(t,x,\xi) + \partial_x[\rho(t,x,\xi)v(\rho(t,x,\xi))]=0, \quad \rho(0,x,\xi)=\rho_0(x,\xi).
\end{align*}
A Lax-Friedrichs scheme is used to compute the local solutions.} The figure indicates that the stochastic convergence behaviour changes as the interaction length decreases. As a reference for both the local and nonlocal model a higher-degree local/nonlocal SG mean  with $K=20$ Galerkin modes is used. For the computations we use a finer grid with $\Delta x=\Delta t=0.00125$. The plot shows the convergence with respect to the stochastic discretization and not the error $\|\rho_\eta-\rho_{\mathrm{loc}}\|$ at fixed stochastic resolution.

\begin{figure}
\begin{subfigure}{0.5\textwidth}
    \includegraphics[width=\linewidth]{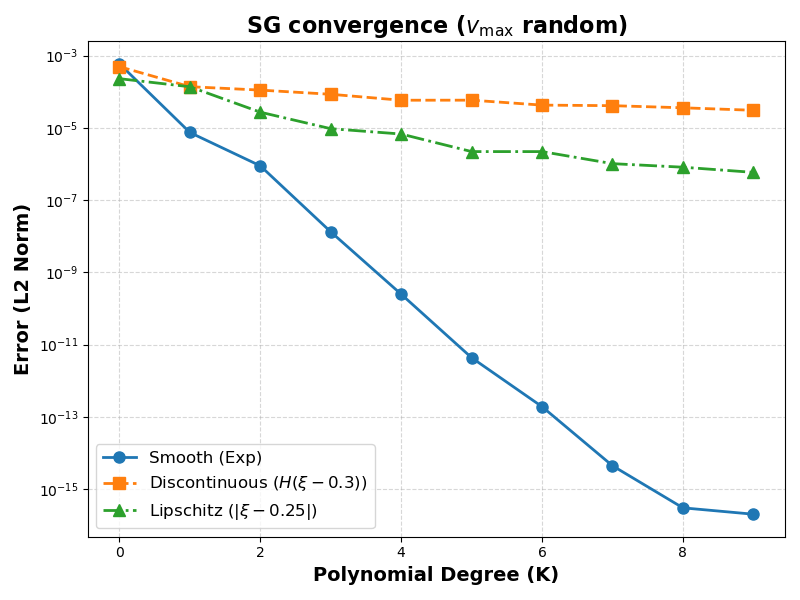}
    \caption{Stochastic Galerkin for random\\ maximal-velocity laws}
    \end{subfigure}\hfil 
    \begin{subfigure}{0.5\textwidth}
    \includegraphics[width=\linewidth]{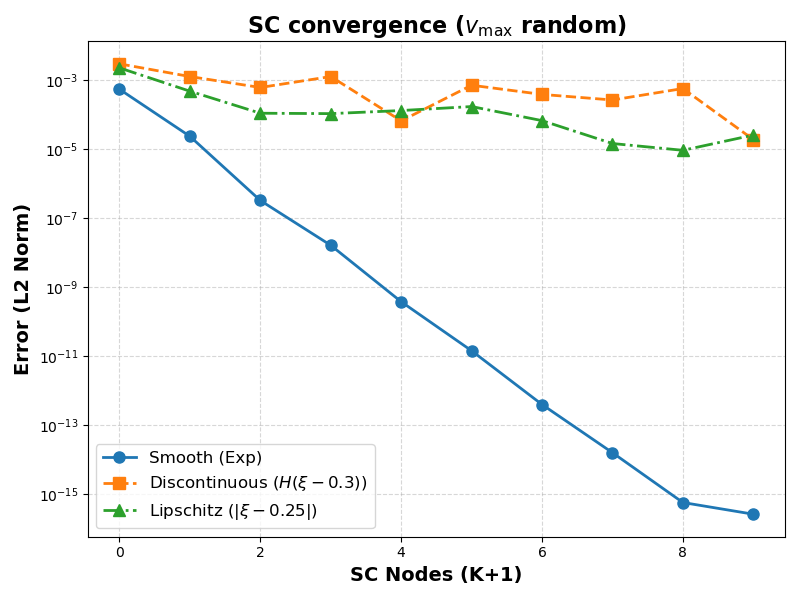}
    \caption{Stochastic Collocation for random\\ maximal-velocity laws}
    \end{subfigure}\hfil
    \centering
    \caption{Convergence for smooth, Lipschitz and discontinuous random maximal-velocity laws.}
    \label{vmax:conv}
\end{figure}

\paragraph{Random maximal velocity} Finally, we apply the stochastic Galerkin and stochastic collocation method to the nonlocal traffic flow model with random maximal velocity
\begin{align*}
    \partial_t\rho+\partial_x\bigl(\rho\,V(\xi)(1-\mathcal M[\rho])\bigr)=0
\end{align*}
where we choose different random maximal velocities given by $V(\xi)=1+0.3e^{\xi}$, $\tilde V(\xi)=1+0.3H(\xi-0.3)$, with $H$ denoting the Heaviside function and $\hat V(\xi)=1+0.3|\xi-0.25|$ where $\xi\sim\mathcal U[-1,1]$. The initial datum is given by $\rho_0(x) = 0.5+0.25\sin(2\pi x)$ and we set $\Delta t=2.5\times10^{-3}$. The projected velocity is evaluated by quadrature using $N_q=200$ collocation points, except for the discontinuous case $\tilde{V}$ where we compute the coefficients exactly by Gauss quadrature on $[0.3,1]$. The first random $V$ is analytic in $\xi$, whereas $\tilde V$ is discontinuous and $\hat V$ only Lipschitz continuous. {For the reference solution we use the exact mean for the discontinuous case, since there are only two possible realizations of $\tilde{V}$} and a SG simulation with $K=20$ Galerkin modes for the other two cases. Figure~\ref{vmax:conv} shows substantially slower stochastic convergence for the Lipschitz and the discontinuous coefficient. This is consistent with the regularity principle underlying Theorem~\ref{thm:gpc_projection}.

\section{Conclusion}\label{sec:conclusion}

We have studied uncertainty propagation in a scalar nonlocal traffic flow model, both analytically and numerically. The key tool in the analysis is that the spatial derivative of the nonlocal term can be bounded without differentiating the density itself. Using this estimate, we proved propagation of $W^{2,\infty}$-regularity and differentiability of the parameter-to-solution map into $C([0,T];L^2(\mathbb R))$, with the derivative given by a linear nonlocal sensitivity equation. The same arguments give measurability and square integrability of the random solution, and they apply to an uncertain maximal velocity as well.\\
{The differentiability result yields a first-order convergence rate for the truncated Legendre gPC projection. Note that exponential convergence would follow from an analytic dependence on the parameter, which is still an open question. However, numerical experiments indicate that such higher regularity is retained for smooth data. In particular, analytic input data lead to a rapid decay of the stochastic error, while a kink in the random initial datum or a discontinuity in the random maximal velocity leads to a much slower convergence.}\\
For the stochastic Galerkin method, we showed that the principal term of the projected system is symmetric hyperbolic, with characteristic speeds in the range of the velocity function, and that the nonlocal term contains no spatial derivatives of the modes. From this we derived a conditional $L^2$ estimate.
At the same time, the analysis does not imply existence, uniqueness, positivity, or realizability for the nonlinear stochastic Galerkin system; these questions have to be addressed separately.

Future work includes higher-order parametric derivatives, and in particular conditions under which the nonlocal dynamics preserve analytic dependence on the parameter. Such a result would provide a direct analytical explanation for the rapid convergence observed in the smooth numerical examples. For the Galerkin system, establishing local well-posedness and developing positivity-preserving discretizations under suitable CFL conditions are natural next steps. Further directions include a complete error analysis separating stochastic, quadrature and space-time discretization errors, the interplay with the nonlocal-to-local limit, and the extension to several uncertain parameters. Since our analysis relies mainly on the structure of the nonlocal operator rather than on features specific to traffic, it should also apply to other models based on nonlocal conservation laws, for instance for certain two-dimensional pedestrian flow models.

\subsubsection*{Acknowledgments}
Funding by the Deutsche Forschungsgemeinschaft (DFG, German Research Foundation) - SPP 2410 Hyperbolic Balance Laws in Fluid Mechanics: Complexity, Scales, Randomness (CoScaRa) is gratefully acknowledged.
E. Iacomini is member of INdAM-GNCS Research Group and was partially supported by the Italian Ministry of University and Research (MUR) through the Fondo Italiano per la Scienza, Bando FIS, CUP F53C25000210001, project code FIS-2023-0133.

\subsubsection*{Use of Generative AI Tools Declaration}
During the preparation and revision of this manuscript, the authors used ChatGPT (OpenAI) and Claude (Anthropic) for language editing, improving clarity and organization, and assisting with the critical review of mathematical arguments and proofs. All AI-assisted suggestions were reviewed and evaluated by the authors, who take full responsibility for the scientific results, mathematical correctness, and final content of the manuscript.

\begin{appendix}
\section{Proofs related to Section \ref{sec:regularity}}
\subsection{Proof of Proposition \ref{prop:w2reg}}\label{app:proof}
\textbf{Proof of 1.}
In the following, we start by formal calculations and assume that $\rho$ is sufficiently smooth.
We will justify this assumption during the proof. 
For simplicity and since $\xi\in U$ is fixed, we neglect the dependence of $\rho$ on $\xi$ during the proof.\\
The maximum principle in Theorem~\ref{thm:wellposed} yields $0\leq\rho\leq \Rmax $ , and, since $W\geq0$ and $\int_0^\eta W=1$, also $0\leq \m\leq \Rmax$. 
For brevity, we define

\[
m:=\m \quad\text{and}\quad   v^{\max}_j:=\|v^{(j)}\|_{L^\infty([0,\Rmax])},\qquad j=1,2,3.
\]
By Lemma~\ref{lem:nonlocal_operator},
\begin{equation}\label{eq:mx-bound}
    \|m_x\|_{L^\infty}\leq C_W\Rmax.
\end{equation} 
Writing \eqref{eq:stoc_id} in nonconservative form gives
\begin{equation}\label{eq:rho-noncons}
    \rho_t+v(m)\rho_x+\rho v'(m)m_x=0.
\end{equation}
Let $p=\rho_x$. Differentiating once in $x$ yields
\begin{equation}\label{eq:p-equation}
    p_t+v(m)p_x+2v'(m)m_xp
    +\rho v''(m)m_x^2+\rho v'(m)m_{xx}=0.
\end{equation}
Moreover, Lemma~\ref{lem:nonlocal_operator} gives
\[
    \|m_{xx}\|_{L^\infty}\leq C_W\|p\|_{L^\infty}.
\]
We estimate \eqref{eq:p-equation} along the characteristics. 
With some abuse of notation the characteristics\footnote{For more details on the characteristics we refer to \cite{KeimerPflug2017,coclite2022existence,KeimerPflug2023Discontinuous}.} are given as the solution of $X'(t)=v(m),\ X(0)=x_0$, such that 
we estimate $p(t,X(t))$ and obtain from \eqref{eq:p-equation} the following
\begin{equation}\label{eq:p-infty-diff}
    \frac{d}{dt}\|p(t)\|_{L^\infty}
    \leq A_1\|p(t)\|_{L^\infty}+B_1,
\quad\text{with}\quad
    A_1=3\Rmax v^{\max}_1C_W,
    \qquad
    B_1=\Rmax^3v^{\max}_2C_W^2.
\end{equation}
Hence
\begin{equation}\label{eq:p-infty}
    \|\rho_x(t)\|_{L^\infty}
    \leq e^{A_1t}\bigl(\|\rho_0'\|_{L^\infty}+B_1t\bigr).
\end{equation}
We define
\[
    P_T:=\sup_{0\leq t\leq T}\|\rho_x(t)\|_{L^\infty}<\infty.
\]
Next, let $q=\rho_{xx}$. Differentiating \eqref{eq:p-equation} once more gives
\begin{align}\label{eq:q-equation}
    q_t+v(m)q_x={}&-3v'(m)m_xq
    -3v''(m)m_x^2p-3v'(m)m_{xx}p \notag\\
    &-\rho v'''(m)m_x^3
    -3\rho v''(m)m_xm_{xx}
    -\rho v'(m)m_{xxx}.
\end{align}
Again by Lemma~\ref{lem:nonlocal_operator},
\[
    \|m_{xx}\|_{L^\infty}\leq C_WP_T,
    \qquad
    \|m_{xxx}\|_{L^\infty}\leq C_W\|q\|_{L^\infty}.
\]
Thus
\begin{equation}\label{eq:q-infty-diff}
    \frac{d}{dt}\|q(t)\|_{L^\infty}
    \leq A_2\|q(t)\|_{L^\infty}+B_2,
\end{equation}
where
\[
    A_2=4\Rmax v^{\max}_1C_W
\quad\text{and}\quad
    B_2=6v^{\max}_2C_W^2\Rmax^2P_T
    +3v^{\max}_1C_WP_T^2
    +v^{\max}_3C_W^3\Rmax^4.
\]
Consequently,
\begin{equation}\label{eq:q-infty}
    \|\rho_{xx}(t)\|_{L^\infty}
    \leq e^{A_2t}\bigl(\|\rho_0''\|_{L^\infty}+B_2t\bigr),
\end{equation}
Hence, if a sufficiently smooth solution exists the $W^{2,\infty}$-norm does not blow up on $[0,T]$.
Now, it remains to justify that the solutions are indeed sufficiently smooth.
This will be achieved by an approximation argument.

Let $\{\varphi_\varepsilon\}_{\varepsilon>0}$ be a family of standard nonnegative mollifiers and set
\[
    \rho_0^\varepsilon:=\varphi_\varepsilon*\rho_0.
\]
Then $\rho_0^\varepsilon\in C^\infty(\mathbb R)$, $\rho_0^\varepsilon\geq0$, and
$
    \rho_0^\varepsilon\longrightarrow\rho_0
    \text{ in }L^1(\mathbb R).
$
Moreover, since convolution commutes with weak differentiation,
\[
    \|\rho_0^\varepsilon\|_{L^1}
    \leq \|\rho_0\|_{L^1},
    \qquad
    \|\partial_x^j\rho_0^\varepsilon\|_{L^\infty}
    \leq
    \|\partial_x^j\rho_0\|_{L^\infty},
    \qquad j=0,1,2.
\]
In particular, the approximating initial data are uniformly bounded in
$L^1(\mathbb R)\cap W^{2,\infty}(\mathbb R)$.

The nonlocal conservation law \eqref{eq:stoc_id} with fixed $\xi \in U$ and under Assumption \ref{as:main} is a special case of the one considered in
\cite{KeimerPflug2023Discontinuous}\footnote{Therefore, we choose the spatially dependent velocity in \cite{KeimerPflug2023Discontinuous} identically equal to one and identify their velocity function and kernel with $v$ and $W$, respectively, after reflecting the kernel.}. Since $v$ admits a smooth extension to $\mathbb R$, $W\in BV(\mathbb R)$, and $\rho_0^\varepsilon\in C^\infty(\mathbb R)$, \cite[Lemma~29]{KeimerPflug2023Discontinuous} implies that the weak solution $\rho^\varepsilon$ corresponding to $\rho_0^\varepsilon$ is a classical solution on a sufficiently small time horizon. The proof of \cite[Theorem~28]{KeimerPflug2023Discontinuous} shows that this time interval can be chosen independently of $\varepsilon$, since the relevant bounds on $\rho_0^\varepsilon$ are uniform.
The maximum principle and the
estimates derived above give bounds that are uniform in
$\varepsilon$, so that the quantities entering the local existence
time remain uniformly bounded.
This allows to repeat the argument finitely many times which
yields a classical solution on $[0,T]$. Concatenating the differential
estimates on these (finitely many) intervals gives the existence of a $C_{T}>0$ with
\[
    \sup_{\varepsilon>0}
    \|\rho_\varepsilon\|_{L^\infty(0,T;W^{2,\infty}(\mathbb R))}
    \leq C_{T}.
\]
Furthermore, since $\rho^\varepsilon$ is a classical solution, equation \eqref{eq:stoc_id} (with fixed $\xi \in U$) and the uniform $W^{2,\infty}$-estimate imply
\[
    \sup_{\varepsilon>0}
    \|\partial_t\rho^\varepsilon\|_{L^\infty((0,T)\times\mathbb R)}
    <\infty.
\]
Note that $\rho^\varepsilon$ is also equicontinuous on every compact subset of $[0,T]\times \R$.
Hence, by the Arzelà--Ascoli theorem and a diagonal argument, there exist a subsequence, not relabelled, and a function $\widetilde\rho$ such that
\[
    \rho^\varepsilon\longrightarrow\widetilde\rho
    \qquad\text{locally uniformly on }[0,T]\times\mathbb R.
\]
Since $W\in L^1(\mathbb R)$ has compact support, this also implies
\[
    \mathcal{M}[\rho^\varepsilon]\longrightarrow \mathcal{M}[\widetilde\rho]
    \qquad\text{locally uniformly on }[0,T]\times\mathbb R.
\]
We may therefore pass to the limit in the weak formulation and conclude that $\widetilde\rho$ is a weak solution of the original problem with initial datum $\rho_0$. By uniqueness of the weak solution, $\widetilde\rho=\rho$.\\
Finally, by the uniform $W^{2,\infty}$-estimate and weak-* compactness, after possibly extracting a further subsequence,
\[
    \partial_x^j\rho^\varepsilon
    \stackrel{*}{\rightharpoonup}
    g_j
    \qquad\text{in }L^\infty((0,T)\times\mathbb R),
    \qquad j=1,2.
\]
Integration by parts and the locally uniform convergence of $\rho_\varepsilon$ show that
$g_j=\partial_x^j\rho$ in the distributional sense. By weak-* lower semicontinuity, we have
\[
    \|\rho\|_{L^\infty(0,T;W^{2,\infty})}
    \leq
    \liminf_{\varepsilon\to0}
    \|\rho^\varepsilon\|_{L^\infty(0,T;W^{2,\infty})}
    \leq C_{T}.
\]
we obtain
\[
    \rho\in L^\infty(0,T;W^{2,\infty}(\mathbb R)),
\]
which proves the $W^{2,\infty}$-regularity.
\begin{remark}
    For simplicity, we have chosen the velocity function in Assumption \ref{as:main} as $v\in C^\infty$. 
    This allows us to apply the results from \cite{KeimerPflug2023Discontinuous}. 
    We can also relax this assumption to  $v\in C^3$ 
    and require then an additional regularization of the velocity function in the previous proof to apply the results from \cite{KeimerPflug2023Discontinuous}.
\end{remark}

\noindent \textbf{Proof of 2.}
Now, we prove the time regularity in
\eqref{eq:H1-time-reg}. By Theorem~\ref{thm:wellposed}
$
    \rho\in C([0,T];L^1(\mathbb R)),
$
and the maximum principle gives
\[
    0\leq \rho(t,x)\leq \Rmax
    \qquad\text{for a.e. }(t,x)\in(0,T)\times\mathbb R.
\]
Consequently, for all $s,t\in[0,T]$,
\[
\begin{aligned}
    \|\rho(t)-\rho(s)\|_{L^2}^2
    &\leq
    \|\rho(t)-\rho(s)\|_{L^\infty}
    \|\rho(t)-\rho(s)\|_{L^1} \leq
    2\Rmax\|\rho(t)-\rho(s)\|_{L^1}.
\end{aligned}
\]
It follows that
\[
    \rho\in C([0,T];L^2(\mathbb R)).
\]
By using integration by parts we obtain the following estimate
\[
    \|\partial_x f\|_{L^2}^2
    \leq
    \|f\|_{L^1}\|\partial_{xx}f\|_{L^\infty},
    \qquad
    f\in L^1(\mathbb R)\cap W^{2,\infty}(\mathbb R).
\]
Let us define
\[
    Q_T
    :=
    \operatorname*{ess\,sup}_{\tau\in(0,T)}
    \|\partial_{xx}\rho(\tau)\|_{L^\infty}.
\]
For $s,t\in(0,T)$, applying the preceding
inequality to $f=\rho(t)-\rho(s)$ gives
\[
\begin{aligned}
    \|\partial_x\rho(t)-\partial_x\rho(s)\|_{L^2}^2
    &\leq
    \|\rho(t)-\rho(s)\|_{L^1}
    \|\partial_{xx}\rho(t)-\partial_{xx}\rho(s)\|_{L^\infty} \leq
    2Q_T
    \|\rho(t)-\rho(s)\|_{L^1}.
\end{aligned}
\]
Since $\rho\in C([0,T];L^1(\mathbb R))$, the map
$t\mapsto\partial_x\rho(t)$, initially defined for almost every
$t\in(0,T)$, therefore admits a unique continuous extension to
$[0,T]$ with values in $L^2(\mathbb R)$. 
Indeed, if $t_n\to t$ through times at which the weak derivative is
defined, then, for every $\varphi\in C_c^\infty(\mathbb R)$,
\[
    \int_{\mathbb R} p(t)\varphi\,dx
    =
    \lim_{n\to\infty}\int_{\mathbb R}\rho_x(t_n)\varphi\,dx
    =
    -\lim_{n\to\infty}\int_{\mathbb R}\rho(t_n)\varphi_x\,dx
    =
    -\int_{\mathbb R}\rho(t)\varphi_x\,dx.
\]
Thus $p(t)=\rho_x(t)$ for every $t\in[0,T]$.
Consequently, $
    \partial_x\rho\in C([0,T];L^2(\mathbb R)),
$
and we have proven the first part of \eqref{eq:H1-time-reg}, i.e.
\[
    \rho\in C([0,T];H^1(\mathbb R)).
\]
By the continuous embedding    $H^1(\mathbb R)\hookrightarrow L^\infty(\mathbb R)$, we also have
\[
    \rho\in C([0,T];L^\infty(\mathbb R)).
\]
Let $m=\mathcal M[\rho]$. Lemma~\ref{lem:nonlocal_operator} yields
\[
\begin{aligned}
    \|m(t)-m(s)\|_{L^\infty}
    &\leq
    \|W\|_{L^1}
    \|\rho(t)-\rho(s)\|_{L^\infty}, \\
    \|m_x(t)-m_x(s)\|_{L^\infty}
    &\leq
    C_W\|\rho(t)-\rho(s)\|_{L^\infty}.
\end{aligned}
\]
Therefore,
\[
    m,m_x\in C([0,T];L^\infty(\mathbb R)).
\]
Since $v$ is sufficiently smooth on $[0,\Rmax]$, it follows that
\[
    v(m)\in C([0,T];L^\infty(\mathbb R))
\quad \text{and} \quad
    v'(m)m_x\in C([0,T];L^\infty(\mathbb R)).
\]
Together with
$
    \rho,\rho_x\in C([0,T];L^2(\mathbb R)),
$
these properties imply
\[
    v(m)\rho_x
    \in C([0,T];L^2(\mathbb R))
\quad \text{and} \quad
    \rho v'(m)m_x
    \in C([0,T];L^2(\mathbb R)).
\]
Indeed, for the first term,
\[
\begin{aligned}
    \|v(m(t))\rho_x(t)-v(m(s))\rho_x(s)\|_{L^2} \leq &
    \|v(m(t))\|_{L^\infty}
    \|\rho_x(t)-\rho_x(s)\|_{L^2} \\
    &+
    \|v(m(t))-v(m(s))\|_{L^\infty}
    \|\rho_x(s)\|_{L^2},
\end{aligned}
\]
and the second term is treated analogously.

Next, we define
\[
    G(t)
    :=
    -v(m(t))\rho_x(t)
    -\rho(t)v'(m(t))m_x(t).
\]
The preceding estimates show that
\[
    G\in C([0,T];L^2(\mathbb R)).
\]
Moreover, \eqref{eq:rho-noncons} gives
\[
    \partial_t\rho=G
\]
in the sense of distributions. Hence
\[
    \rho(t)
    =
    \rho_0+\int_0^t G(\tau)\,\mathrm{d}\tau
    \qquad\text{in }L^2(\mathbb R).
\]
The right-hand side is continuously differentiable as an
$L^2(\mathbb R)$-valued function. Therefore,
\[
    \rho\in C^1([0,T];L^2(\mathbb R)),
\]
which proves the second part of \eqref{eq:H1-time-reg}.
\subsection{Proof of Lemma \ref{lem:local-transport}}\label{app:proof-loc-transport}
\begin{proof}
From
\cite[Lemma~2.6]{KeimerPflug2017}, we obtain
\[
    X\bigl[t,X[s,y](t)\bigr](s)=y
\quad \text{and}\quad
    \partial_xX\bigl[t,X[s,y](t)\bigr](s)
    =
    \frac{1}{\partial_yX[s,y](t)}.
\]
Consequently,
\[
    [S_a(t,s)q]\bigl(X[s,y](t)\bigr)
    =
    \frac{q(y)}{\partial_yX[s,y](t)}.
\]
Using the change of variables $x=X[s,y](t)$, we get
\[
\begin{aligned}
    \|S_a(t,s)q\|_{L^2}^2
    &=
    \int_{\R}
    \frac{|q(y)|^2}{\partial_yX[s,y](t)}\,\mathrm dy \leq
    \exp\left(
        \int_s^t\|a_x(\tau)\|_{L^\infty}\,\mathrm d\tau
    \right)
    \|q\|_{L^2}^2.
\end{aligned}
\]
This proves \eqref{eq:local-transport-L2}. 

We next prove the time continuity. Set
\[
    A^\infty:=\|a\|_{L^\infty((0,T)\times\R)},
    \qquad
    A_x^\infty:=\|a_x\|_{L^\infty((0,T)\times\R)}.
\]
The integral equation for the characteristics and the derivative
formula give
\[
    \|X[t,\cdot](s)-\operatorname{Id}\|_{L^\infty}
    \leq A^\infty|t-s|
    \quad\text{and}\quad
    \|\partial_xX[t,\cdot](s)-1\|_{L^\infty}
    \leq e^{A^\infty_x|t-s|}-1.
\]
Hence, for $q\in C_c^\infty(\R)$,
\[
    S_a(t,s)q
    =
    q\bigl(X[t,\cdot](s)\bigr)\partial_xX[t,\cdot](s)
    \longrightarrow q
    \quad\text{in }L^2(\R)
\]
as $t\to s$. Indeed, the characteristics converge uniformly to the
identity, their derivatives converge uniformly to one, and boundedness
of $a$ implies that all occurring functions are supported in one
common compact set.

Let
\[
    C_{0,T}:=\exp\left(\frac{TA^\infty_x}{2}\right).
\]
The operators $S_a(t,s)$ are uniformly bounded by $C_{0,T}$. For an
arbitrary $q\in L^2(\R)$, choose
$q_k\in C_c^\infty(\R)$ with $q_k\to q$ in $L^2(\R)$. Then
\[
\begin{aligned}
    \|S_a(t,s)q-q\|_{L^2}
    &\leq
    \|S_a(t,s)(q-q_k)\|_{L^2}
    +\|S_a(t,s)q_k-q_k\|_{L^2}
    +\|q_k-q\|_{L^2}
    \\
    &\leq
    (C_{0,T}+1)\|q-q_k\|_{L^2}
    +\|S_a(t,s)q_k-q_k\|_{L^2}.
\end{aligned}
\]
First choosing $k$ sufficiently large and then letting $t\to s$
proves
\[
    S_a(t,s)q\longrightarrow q
    \quad\text{in }L^2(\R).
\]
This proves continuity at the initial time $s$.
Since the bounds above depend only on $|t-s|$, and the change of variables in the proof of
\eqref{eq:local-transport-L2} gives $\|S_a(t,s)\|_{\mathcal L(L^2)}\le C_{0,T}$ also for $t<s$, the same
argument yields $S_a(t,s)q\to q$ in $L^2(\mathbb R)$ as $|t-s|\to 0$, with either argument varying.
To obtain continuity
at an arbitrary time, observe that uniqueness of the characteristics
gives
\[
    X[t,x](s)
    =
    X\bigl[r,X[t,x](r)\bigr](s).
\]
Differentiating this identity with respect to $x$ and recalling the
definition of $S_a$ yields
\begin{equation}\label{eq:conc_id}
        S_a(t,r)S_a(r,s)=S_a(t,s).
\end{equation}
Since \eqref{eq:conc_id} holds, for all $r,s,t\in[0,T]$, we obtain for fixed  $r,s\in[0,T]$
\[
\begin{aligned}
    \|S_a(t,s)q-S_a(r,s)q\|_{L^2}
    &=
    \|S_a(t,r)S_a(r,s)q-S_a(r,s)q\|_{L^2}
    \longrightarrow0
\end{aligned}
\]
as $t\to r$.
This proves the desired time continuity of
$S_a(t,s)q$.
For joint continuity, \eqref{eq:conc_id} gives $S_a(t',s')=S_a(t',s)S_a(s,s')$, hence
\[
\|S_a(t',s')q-S_a(t,s)q\|_{L^2}\le C_{0,T}\|S_a(s,s')q-q\|_{L^2}+\|S_a(t',s)q-S_a(t,s)q\|_{L^2}\longrightarrow 0
\]
as $(s',t')\to(s,t)$.

For smooth, compactly supported initial data and source terms, the
characteristic formula in
\cite[Lemma~2.11]{KeimerPflug2017} gives the formula \eqref{eq:sol-operator-source}
and shows that this function is a weak solution.

For general $q_0\in L^2(\R)$ and
$g\in L^1(0,T;L^2(\R))$, choose
\[
    q_{0,n}\in C_c^\infty(\R),
    \qquad
    q_{0,n}\longrightarrow q_0
    \quad\text{in }L^2(\R),
\]
and
\[
    g_n\in C_c^\infty((0,T)\times\R),
    \qquad
    g_n\longrightarrow g
    \quad\text{in }L^1(0,T;L^2(\R)).
\]
Define
\[
    q_n(t)
    :=
    S_a(t,0)q_{0,n}
    +
    \int_0^tS_a(t,\tau)g_n(\tau)\,\mathrm d\tau.
\]
By the first assertion and dominated convergence, each
$q_n$ belongs to $C([0,T];L^2(\R))$ and is a weak solution
corresponding to $q_{0,n}$ and $g_n$. Moreover,
\[
\begin{aligned}
    \sup_{t\in[0,T]}
    \|q_n(t)-q_m(t)\|_{L^2}
    \leq
    C_{0,T}\Bigl(
        \|q_{0,n}-q_{0,m}\|_{L^2}
        +
        \|g_n-g_m\|_{L^1(0,T;L^2)}
    \Bigr).
\end{aligned}
\]
Consequently, $(q_n)_n$ is a Cauchy sequence in
$C([0,T];L^2(\R))$ and therefore converges to some
$q\in C([0,T];L^2(\R))$. Passing to the limit in the
characteristic representation gives
\[
    q(t)
    =
    S_a(t,0)q_0
    +
    \int_0^tS_a(t,\tau)g(\tau)\,\mathrm d\tau.
\]
The weak formulation passes to the limit as well.\newline
Finally, let $q_1,q_2\in C([0,T];L^2(\R))$ be two weak
solutions with the same initial datum and source term. Then
$w:=q_1-q_2$ is a weak solution of the homogeneous equation with
zero initial datum. Moreover,
\[
    C([0,T];L^2(\R))
    \subset C([0,T];L^1_{\mathrm{loc}}(\R)).
\]
Hence $w\in C([0,T];L^1_{\mathrm{loc}}(\R))$, and uniqueness in
\cite[Lemma~2.12]{KeimerPflug2017} yields $w=0$. Therefore
$q_1=q_2$.

It remains to consider the $H^1$-regularity of the third assertion. 
The additional spatial regularity, i.e. $ a\in L^\infty(0,T;W^{2,\infty}(\R))$, implies that
$x\mapsto X[t,x](s)$ belongs to $W^{2,\infty}(\R)$.
Indeed, for almost every $x\in\R$ we obtain
\[
\begin{aligned}
    \partial_x^2X[t,x](s)
    &=
    \partial_xX[t,x](s)
    \int_t^s
    a_{xx}\bigl(\tau,X[t,x](\tau)\bigr)
    \partial_xX[t,x](\tau)\,\mathrm d\tau ,
\end{aligned}
\]
which is uniformly bounded in $L^\infty(\R)$ for
$0\leq s\leq t\leq T$.

For $q\in C_c^\infty(\R)$, we get
\[
\begin{aligned}
    \partial_x S_a(t,s)q
    &=
    q_x\bigl(X[t,\cdot](s)\bigr)
    \bigl(\partial_xX[t,\cdot](s)\bigr)^2
    +
    q\bigl(X[t,\cdot](s)\bigr)
    \partial_x^2X[t,\cdot](s).
\end{aligned}
\]
The bounds on the first and second derivatives of the
characteristics, together with a change of variables, give
\[
    \|S_a(t,s)q\|_{H^1}
    \leq C_{1,T}\|q\|_{H^1},
    \qquad 0\leq s\leq t\leq T,
\]
where $C_{1,T}$ depends only on $T$, $A^\infty_x$, and
$\|a_{xx}\|_{L^\infty((0,T)\times\R)}$. 
For $q\in H^1(\R)$, choose $q_n\in C_c^\infty(\R)$ such that
$q_n\to q$ in $H^1(\R)$. The estimate above shows that
$S_a(t,s)q_n$ is a Cauchy sequence in $H^1(\R)$. Since $S_a(t,s)$ is already
bounded on $L^2(\R)$, its $H^1$-limit coincides with
$S_a(t,s)q$. Passing to the limit therefore gives
\[
    \|S_a(t,s)q\|_{H^1}
    \leq C_{1,T}\|q\|_{H^1},
\]
which proves \eqref{eq:local-transport-H1}.

Finally, as $t\to s$, the estimates obtained above imply
\[
    X[t,\cdot](s)\longrightarrow \operatorname{Id},       
    \quad\partial_xX[t,\cdot](s)\longrightarrow 1,
        \quad
    \partial_x^2X[t,\cdot](s)\longrightarrow 0,
\quad \text{each in }L^\infty(\R).
\]
The representation of $S_a(t,s)q$ and its weak derivative therefore
shows that
\[
    S_a(t,s)q\longrightarrow q
    \quad\text{in }H^1(\R)
\]
for $q\in C_c^\infty(\R)$. 
For an arbitrary $q\in H^1(\R)$, choose
$q_n\in C_c^\infty(\R)$ with $q_n\to q$ in $H^1(\R)$. Then
\[
\begin{aligned}
    \|S_a(t,s)q-q\|_{H^1}
    &\leq
    (C_{1,T}+1)\|q-q_n\|_{H^1}
    +\|S_a(t,s)q_n-q_n\|_{H^1}.
\end{aligned}
\]
First choosing $n$ sufficiently large and then letting $t\to s$
shows that
\[
    S_a(t,s)q\longrightarrow q
    \quad\text{in }H^1(\R).
\]
Since these bounds depend only on $|t-s|$, \eqref{eq:local-transport-H1} and the convergence
$S_a(t,s)q\to q$ in $H^1(\mathbb R)$ also hold for $t<s$, and joint continuity follows from
\eqref{eq:conc_id} exactly as in the $L^2$ case.
\end{proof}
\subsection{Proof of Lemma \ref{lem:linearized-estimate}}\label{app:proof-lin-estimate}
\begin{proof}
Throughout, $S_a(t,s)$ denotes the solution operator of the local
transport equation provided by Lemma~\ref{lem:local-transport}. Set
\[
    B(t)w
    :=
    -\partial_x\bigl(b(t)\mathcal M[w]\bigr)
    =
    -b_x(t)\mathcal M[w]
    -b(t)\partial_x\mathcal M[w].
\]
By Lemma~\ref{lem:nonlocal_operator},
\[
    \|B(t)w\|_{L^2}
    \leq
    \kappa(t)\|w\|_{L^2},
\quad\text{
where
}
    \kappa(t)
    :=
    \|b_x(t)\|_{L^\infty}\|W\|_{L^1(0,\eta)}
    +
    \|b(t)\|_{L^\infty}C_W.
\]
Thus
\[
    B\in L^\infty
    \bigl(0,T;\mathcal L(L^2(\R))\bigr).
\]

If $b\in L^\infty(0,T;W^{2,\infty}(\R))$, then, for
$w\in H^1(\R)$,
\[
\begin{aligned}
    \partial_xB(t)w
    &=
    -b_{xx}(t)\mathcal M[w]
    -2b_x(t)\partial_x\mathcal M[w]
    -b(t)\partial_x\mathcal M[w_x].
\end{aligned}
\]
Another application of Lemma~\ref{lem:nonlocal_operator} therefore
gives
\[
    \|B(t)w\|_{H^1}
    \leq
    \kappa_1(t)\|w\|_{H^1},\quad \text{with }\kappa_1(t) := \kappa(t)+  \|b_{xx}(t)\|_{L^\infty}\|W\|_{L^1(0,\eta)}
    +
    2\|b_x(t)\|_{L^\infty}C_W.
\]
Consequently,
\[
    B\in L^\infty
    \bigl(0,T;\mathcal L(H^1(\R))\bigr).
\]

For the $L^2$-result, let $\mathcal X=L^2(\R)$. Under the additional
assumptions of the $H^1$-result, let $\mathcal X=H^1(\R)$ and recall
that $f=0$. Lemma~\ref{lem:local-transport} gives
\[
    C_{a,T}
    :=
    \sup_{0\leq s\leq t\leq T}
    \|S_a(t,s)\|_{\mathcal L(\mathcal X)}
    <\infty
\]
and, for every fixed $s\in[0,T]$ and $q\in\mathcal X, $ the map
\[
    [s,T]\ni t\longmapsto S_a(t,s)q\in\mathcal X
\]
is continuous.

For $w\in C([0,T];\mathcal X)$, we define
\[
    [\Phi w](t)
    :=
    S_a(t,0)z_0
    +
    \int_0^t
    S_a(t,s)\bigl(B(s)w(s)+f(s)\bigr)\,\mathrm ds.
\]
By Lemma \ref{lem:local-transport}, for fixed $t\in [0,T]$ and $q\in \mathcal X$, the map
\[
    [0,t]\ni s\longmapsto S_a(t,s)q\in \mathcal{X}
\]
is continuous. Hence the integral defining $\Phi w$ is a well-defined
Bochner integral.

To verify its continuity in the terminal time, set
\[
    h_w(s):=B(s)w(s)+f(s)\in L^1(0,T;\mathcal X),
\]
where $f=0$ when $\mathcal X=H^1(\mathbb R)$. If $t_n\to t$, then
\[
\begin{aligned}
\left\|
    \int_0^{t_n}S_a(t_n,s)h_w(s)\,\mathrm ds
    -
    \int_0^tS_a(t,s)h_w(s)\,\mathrm ds
\right\|_{\mathcal X}
\leq &
\int_0^{\min\{t_n,t\}}
    \left\|
        \bigl(S_a(t_n,s)-S_a(t,s)\bigr)h_w(s)
    \right\|_{\mathcal X}\,\mathrm ds\\
    &
+
C_{a,T}
\int_{\min\{t_n,t\}}^{\max\{t_n,t\}}
    \|h_w(s)\|_{\mathcal X}\,\mathrm ds .
\end{aligned}
\]
The first term converges to zero by the continuity of
$t\mapsto S_a(t,s)q$ and dominated convergence, since its integrand is
bounded by $2C_{a,T}\|h_w(s)\|_{\mathcal X}$. The second term converges to zero
because $h_w\in L^1(0,T;{\mathcal X})$. Together with the continuity of
$t\mapsto S_a(t,0)z_0$, this proves
\[
    \Phi w\in C([0,T];{\mathcal X}).
\]
Next, we set
\[
    C_{B,T}
    :=
    \operatorname*{ess\,sup}_{t\in(0,T)}
    \|B(t)\|_{\mathcal L(\mathcal X)}
\]
and equip $C([0,T];\mathcal X)$ for $\Lambda>0$ with the equivalent norm
\[
    \|w\|_\Lambda
    :=
    \sup_{t\in[0,T]}e^{-\Lambda t}\|w(t)\|_{\mathcal X}.
\]
Then
\[
    \|\Phi w-\Phi\widetilde w\|_\Lambda
    \leq
    \frac{C_{a,T}C_{B,T}}{\Lambda}
    \|w-\widetilde w\|_\Lambda.
\]
Hence $\Phi$ is a contraction for
\[
    \Lambda>C_{a,T}C_{B,T}
\]
and has a unique fixed point in $C([0,T];\mathcal X)$.

For $\mathcal X=L^2(\R)$, the second assertion of
Lemma~\ref{lem:local-transport} shows that the fixed-point identity
is equivalent to the weak formulation of
\eqref{eq:linearized-abstract}. Conversely, every weak solution in
$C([0,T];L^2(\R))$ satisfies the same fixed-point identity because
\[
    B(\cdot)z(\cdot)+f(\cdot)
    \in L^1(0,T;L^2(\R)).
\]
This proves existence and uniqueness in $C([0,T];L^2(\R))$.

Under the additional $H^1$-assumptions, the fixed-point argument in
$\mathcal X=H^1(\R)$ gives an $H^1$-valued solution. Since it is also
an $L^2$-solution, uniqueness in $C([0,T];L^2(\R))$ shows that it
coincides with the solution constructed above.

It remains to prove the estimates \eqref{eq:linearized-L2-estimate} and \eqref{eq:linearized-H1-estimate}. We define
\[
    A(s,t)
    :=
    \frac12
    \int_s^t\|a_x(\tau)\|_{L^\infty}\,\mathrm d\tau.
\]
The fixed-point identity and
\eqref{eq:local-transport-L2} yield
\[
\begin{aligned}
    \|z(t)\|_{L^2}
    &\leq
    e^{A(0,t)}\|z_0\|_{L^2}
      +
    \int_0^t
    e^{A(s,t)}
    \left(
        \kappa(s)\|z(s)\|_{L^2}
        +
        \|f(s)\|_{L^2}
    \right)\,\mathrm ds.
\end{aligned}
\]
Since
\[
    A(0,t)=A(0,s)+A(s,t),
\]
multiplication by $e^{-A(0,t)}$ and Grönwall's inequality give
\[
\begin{aligned}
    \|z(t)\|_{L^2}
    &\leq
    \exp\left(
        A(0,t)+\int_0^t\kappa(s)\,\mathrm ds
    \right)
    \left(
        \|z_0\|_{L^2}
        +
        \int_0^t\|f(s)\|_{L^2}\,\mathrm ds
    \right),
\end{aligned}
\]
which proves \eqref{eq:linearized-L2-estimate}.

Finally, under the additional $H^1$-assumptions,
\eqref{eq:local-transport-H1} and the estimate for $B$ give
\[
\begin{aligned}
    \|z(t)\|_{H^1}
    &\leq
    C_{1,T}\|z_0\|_{H^1}
    +
    C_{1,T}\|\kappa_1\|_{L^\infty(0,T)}
    \int_0^t\|z(s)\|_{H^1}\,\mathrm ds.
\end{aligned}
\]
A final application of Grönwall's inequality proves
\eqref{eq:linearized-H1-estimate}.
\end{proof}
\end{appendix}

\bibliography{ref_SG,ref_additions}
\bibliographystyle{siam}
\end{document}